\documentclass[11pt]{article}

\usepackage{amsmath,diagbox}
\usepackage{indentfirst}
\usepackage{mathrsfs}
\usepackage{amsfonts}
\usepackage{arydshln}
\usepackage{enumerate}
\usepackage{setspace}
\usepackage{amssymb,amsthm,cases}
\usepackage{amsbsy,pifont}
\usepackage{latexsym,diagbox,tabularx}
\usepackage{amsmath,amscd,bbm,multirow}
\usepackage{graphicx,epsfig,extarrows,dsfont,mathtools}
\usepackage[final,allcolors=blue,colorlinks=true]{hyperref}
\usepackage[normalem]{ulem}
\input xy
\usepackage{caption,subcaption} 

\usepackage{enumerate}

\numberwithin{equation}{section}

\theoremstyle{plain}
\newtheorem{theorem}{Theorem}[section]

\newtheorem{lemma}[theorem]{Lemma}

\theoremstyle{definition}

\newtheorem{remark}[theorem]{Remark}

\DeclareSymbolFont{txfontsA}{U}{txmia}{m}{it}
\SetSymbolFont{txfontsA}{bold}{U}{txmia}{bx}{it}
\DeclareFontSubstitution{U}{txmia}{m}{it}
\DeclareMathSymbol{\upalpha}{\mathord}{txfontsA}{"0B}
\DeclareMathSymbol{\upbeta}{\mathord}{txfontsA}{"0C}
\DeclareMathSymbol{\upgamma}{\mathord}{txfontsA}{"0D}
\DeclareMathSymbol{\updelta}{\mathord}{txfontsA}{"0E}
\DeclareMathSymbol{\upepsilon}{\mathord}{txfontsA}{"0F}
\DeclareMathSymbol{\upzeta}{\mathord}{txfontsA}{"10}
\DeclareMathSymbol{\upeta}{\mathord}{txfontsA}{"11}
\DeclareMathSymbol{\uptheta}{\mathord}{txfontsA}{"12}
\DeclareMathSymbol{\upiota}{\mathord}{txfontsA}{"13}
\DeclareMathSymbol{\upkappa}{\mathord}{txfontsA}{"14}
\DeclareMathSymbol{\uplambda}{\mathord}{txfontsA}{"15}
\DeclareMathSymbol{\upmu}{\mathord}{txfontsA}{"16}
\DeclareMathSymbol{\upnu}{\mathord}{txfontsA}{"17}
\DeclareMathSymbol{\upxi}{\mathord}{txfontsA}{"18}
\DeclareMathSymbol{\uppi}{\mathord}{txfontsA}{"19}
\DeclareMathSymbol{\uprho}{\mathord}{txfontsA}{"1A}
\DeclareMathSymbol{\upsigma}{\mathord}{txfontsA}{"1B}
\DeclareMathSymbol{\uptau}{\mathord}{txfontsA}{"1C}
\DeclareMathSymbol{\upupsilon}{\mathord}{txfontsA}{"1D}
\DeclareMathSymbol{\upphi}{\mathord}{txfontsA}{"1E}
\DeclareMathSymbol{\upchi}{\mathord}{txfontsA}{"1F}
\DeclareMathSymbol{\uppsi}{\mathord}{txfontsA}{"20}
\DeclareMathSymbol{\upomega}{\mathord}{txfontsA}{"21}
\DeclareMathSymbol{\upvarepsilon}{\mathord}{txfontsA}{"22}
\DeclareMathSymbol{\upvartheta}{\mathord}{txfontsA}{"23}
\DeclareMathSymbol{\upvarpi}{\mathord}{txfontsA}{"24}
\DeclareMathSymbol{\upvarrho}{\mathord}{txfontsA}{"25}
\DeclareMathSymbol{\upvarsigma}{\mathord}{txfontsA}{"26}
\DeclareMathSymbol{\upvarphi}{\mathord}{txfontsA}{"27}                   

\DeclareSymbolFont{ugmL}{OMX}{mdugm}{m}{n}
\SetSymbolFont{ugmL}{bold}{OMX}{mdugm}{b}{n}
\DeclareMathAccent{\wideparen}{\mathord}{ugmL}{"F3}

\def\pt{\partial}

\def\ra{\rightarrow}

\def\s{\subseteq}

\def\e{\epsilon}

\def\ol{\overline}

\def\vp{\varphi}

\def\es{\emptyset}

\def\om{\omega}
\def\Om{\Omega}
\def\la{\lambda}
\def\al{\alpha}
\def\be{\beta}
\def\de{\delta}

\def\si{\sigma}

\def\Ga{\Gamma}
\def\La{\Lambda}

\def\ts{\times}

\def\iy{\infty}

\def\f{\frac}

\def\Span{{\rm{span}}}

\def\df{\mathrm d}

\def\wt{\widetilde}
\def\wh{\widehat}

\def\hra{\hookrightarrow}

\def\mcH{\mathcal{H}}

\def\mcA{\mathcal{A}}

\def\mcR{\mathcal{R}}

\def\mcD{\mathcal{D}}

	\DeclareMathOperator{\Div}{div}

	\DeclareMathOperator{\dist}{dist}

	\DeclareMathOperator{\supp}{{supp}}

	\newcommand{\R}{\mathbb R}
	\newcommand{\N}{\mathbb N}

\begin{document}

\title{Null Controllability and Lack of Controllability for a Two-Dimensional Completely Degenerate Parabolic Equation }

\author{ 
	Dong-Hui Yang 
	\thanks{ School of Mathematics and Statistics, Central South University, Changsha 410075, P.R. China, donghyang@outlook.com}~~~
	Mengze Gu
	\thanks{The corresponding author: School of Mathematics and Science, Changsha Normal University, Changsha 410083, China, gu3059268737@gmail.com}~~~
	Ghadir Shokor
	\thanks{School of Mathematics and Statistics, Beijing Institute of Technology, Beijing 100081, P.R. China, ghadirshokor1@gmail.com}~~~
	Yuanzhi Zhou
	\thanks{ School of Mathematics and Statistics, Central South University, Changsha 410075, P.R. China, 262111122@csu.edu.cn}
}

\date{}

\maketitle{}


\begin{abstract}
In this paper, we investigate the well-posedness and interior null controllability of a two-dimensional completely degenerate parabolic equation on the unit square $\Omega = (0,1)^2$:
\begin{equation*}
	\partial_t y - \operatorname{div}(x_2^\alpha \nabla y) = \chi_\omega f  \text{ in } \Omega \times (0,T),
\end{equation*}
subject to a weighted homogeneous Neumann boundary condition on the degenerate boundary $\{x_2 = 0\}$ and homogeneous Dirichlet boundary conditions on the remaining boundary portions, where $\alpha \in [1,2)$ and the control region $\omega \subset \Omega$ is separated from the degenerate boundary (i.e., $\omega \subset \{x = (x_1, x_2) \in \Omega \colon x_2 > a\}$ for some $a \in (0,1)$). First, by exploiting a structural property of the underlying weighted Sobolev spaces, we bypass complicated divergence-type spaces, establish a generalized Green's formula, and prove the well-posedness of the system. Second, using the method of separation of variables together with Rayleigh quotient bounds and Agmon-type exponential decay estimates for the associated one-dimensional degenerate Sturm-Liouville eigenfunctions, we uncover a sharp dichotomy in null controllability via the Hilbert Uniqueness Method. Specifically, in the strongly degenerate regime $\alpha \in (1,2)$, the system fails to be null controllable at any time $T > 0$. In the critical regime $\alpha = 1$, we prove that null controllability fails for any $T \in (0,a]$, whereas for horizontal strip controls $\omega = (0,1) \times (a,b)$ ($0 < a < b < 1$), the system is null controllable at time $T$ if and only if $T > a$.
	
	\medskip 
	
	
	
\end{abstract}

\section{Introduction}\label{S1}

Controllability is a central branch of mathematical control theory that has been extensively developed since the 1960s. Numerous works have been devoted to the controllability of uniformly parabolic and hyperbolic partial differential equations (see, e.g., \cite{Barcena,Coron,Fursikov,Komornik,Lasiecka1,Lions,Rousseau,Weiss,Yang5,Yao,Zuazua}). A milestone contribution is J.-L.~Lions' Hilbert Uniqueness Method (HUM) \cite{Lions}, which establishes that the exact or null controllability of a linear evolution system is equivalent to a suitable observability inequality for its adjoint system. By the 1990s and early 2000s, the null controllability theory for uniformly parabolic equations had been largely settled; we refer to \cite{Fursikov,Lasiecka1,Lions,Rousseau,Zuazua} for foundational results in this direction.

Since the 2000s, significant attention has shifted toward the controllability of degenerate partial differential equations. In the one-dimensional setting, degenerate Sturm-Liouville equations have been extensively investigated by many authors \cite{Alabau,Alabau1,Akil,Buffe,Cannarsa1,Cannarsa2,Guo,Zhang}. In higher dimensions, considerable progress has been achieved for the two-dimensional Grushin-type operators \cite{Beauchard,Vanlaere}, other two-dimensional degenerate operators \cite{Araruna,Cannarsa,Yang,Yang4,Yang9,Yang10,Yang2,Yang3,Yang6}, as well as several classes of higher-dimensional degenerate partial differential equations \cite{Yang7,Yang8}. We note that the HUM remains valid for degenerate partial differential equations (see, e.g., \cite{Yang2}).

In this paper, we investigate the well-posedness and null controllability of the following two-dimensional degenerate parabolic equation:
\begin{equation}\label{12.01.1}
	\begin{cases}
		\partial_{t}y - \operatorname{div}(x_2^{\alpha}\nabla y) = \chi_\omega f, & \text{in } Q,  \\
		x_2^{\alpha}\frac{\partial y}{\partial \nu} = 0, & \text{on } \Gamma_2^0 \times (0,T), \\
		y = 0, & \text{on } \Gamma \times (0,T),\\
		y(0) = y_0, & \text{in } \Omega,
	\end{cases}
\end{equation}
where $\alpha \in [1,2)$ is a given degeneracy parameter, $\Omega = (0,1)^2$, and $\omega \s  \{x = (x_1, x_2) \in \Omega \colon x_2 > a\}$ is a nonempty open control region for some $a \in (0,1)$. Moreover, $Q = \Omega \times (0,T)$ and $\Sigma = \partial\Omega \times (0,T)$ for $T > 0$, with the control $f \in L^2(Q)$ and the initial datum $y_0 \in L^2(\Omega)$. Here, the boundary portions of $\partial\Omega$ are defined by
\begin{equation*}
	\Gamma_1^i = \{x \in \overline{\Omega} \colon x_1 = i\}   \text{ and }   \Gamma_2^i = \{x \in \overline{\Omega} \colon x_2 = i\}   \text{ for } i = 0,1,
\end{equation*}
along with $\Gamma = \partial\Omega - \Gamma_2^0$. Finally, we denote the weight function and the degenerate elliptic operator by
\begin{equation*}
	w(x) = x_2^\alpha, \quad \mathcal{A}y = -\operatorname{div}(x_2^\alpha \nabla y).
\end{equation*}

For completely degenerate parabolic equations of the form \eqref{12.01.1}---in which all diagonal entries of the diffusion matrix degenerate simultaneously---existing results are scarce. To the best of our knowledge, the only available work is \cite{Yang10}, where the authors established an observability estimate for the adjoint system of \eqref{12.01.1} in the weakly degenerate regime $\al \in (0,1)$. In contrast, for the strongly degenerate regime $\al \in [1,2)$, a weighted homogeneous Neumann boundary condition naturally arises on the degenerate boundary $\Ga_2^0$. Although important contributions to related degenerate problems with $\al \in [1,2)$ can be found in \cite{Araruna,Cannarsa}, the completely degenerate equation \eqref{12.01.1} differs fundamentally from those models because the underlying test function space is distinct (see Section~\ref{S2.3}). Furthermore, previous studies on the case $\al \in [1,2)$ did not exploit a key structural property of the weighted Sobolev space (see Lemma~\ref{12.01.L2}); by leveraging this simple property, we bypass complicated divergence-type Sobolev spaces and directly derive a generalized Green's formula (see Theorem~\ref{12.02.T1}). Most importantly, unlike the models in \cite{Araruna,Cannarsa}, the null controllability of \eqref{12.01.1} exhibits a sharp dichotomy: it fails when $\al \in (1,2)$ for any $T > 0$, whereas in the critical case $\al = 1$, for horizontal strip controls $\omega = (0,1) \times (a,b)$ with $0<a<b<1$, it holds if and only if $T>a$.

We organize this paper as follows. Section~\ref{S2} develops the weighted Sobolev space framework and establishes trace results, Hardy inequalities, a generalized
Green's formula, and well-posedness for \eqref{12.01.1}. Section~\ref{S3} uses separation of variables to reduce \eqref{12.01.1} to the one-dimensional problems \eqref{12.02.11}. Section~\ref{S4} establishes the null controllability and non-null controllability results.

The main results of this paper are summarized in Lemmas~\ref{12.01.L2} and \ref{12.02.L2}, together with Theorems~\ref{12.02.T1}, \ref{12.02.T2}, \ref{12.03.T1}, and \ref{12.03.T2}. We remark that although the system \eqref{12.01.1} lacks null controllability when $\al \in (1,2)$ (or when $\al = 1$ and $T \leq a$), one can still investigate its approximate controllability as well as other related control problems in future work.

\section{Preliminaries}\label{S2} 

In this section, we collect several preliminary results on weighted Sobolev spaces, trace properties, Hardy's inequality, a generalized Green's formula, and the well-posedness of mild solutions to \eqref{12.01.1}.

\subsection{Weighted Sobolev spaces}\label{S2.1}

Denote by $\mcD'(\Om)$ the dual space of $\mcD(\Om) = C_0^\iy(\Om)$ (i.e., the space of distributions on $\Om$). 
We first define the weighted Sobolev space 
\begin{equation*}
	\wh H^1(\Om; w) = \left\{ u \in L^2(\Om) \colon \nabla u \in [\mcD'(\Om)]^2 \text{ and } \int_\Om |\nabla u|^2 w \, dx < +\infty \right\},
\end{equation*}
equipped with the inner product and norm
\begin{equation}\label{12.01.3}
	(u, v)_{\wh H^1(\Om; w)} = \int_\Om (\nabla u \cdot \nabla v) w \, dx + \int_\Om u v \, dx, \quad \|u\|_{\wh H^1(\Om; w)} = (u, u)_{\wh H^1(\Om; w)}^{\f{1}{2}}. 
\end{equation} 
Next, we define
\begin{equation}\label{12.01.2}
	H^1(\Om; w) = \text{the closure of } C^\infty(\overline{\Om}) \text{ in } \wh H^1(\Om; w),
\end{equation}
and the higher-order weighted space
\begin{equation*}
	H^2(\Om; w) = \left\{ u \in H^1(\Om; w) \colon \mathcal{A} u \in L^2(\Om) \right\},
\end{equation*}
endowed with the inner product and norm
\begin{equation*}
	(u, v)_{H^2(\Om; w)} = \int_\Om (\mathcal{A} u)(\mathcal{A} v) \, dx + (u, v)_{H^1(\Om; w)}, \quad \|u\|_{H^2(\Om; w)} = (u, u)_{H^2(\Om; w)}^{\f{1}{2}}. 
\end{equation*}
Note that $(u, v)_{H^1(\Om; w)}$ and $\|u\|_{H^1(\Om; w)}$ denote the restrictions of the inner product and norm of $\wh H^1(\Om; w)$ to $H^1(\Om; w)$. From \cite{GC,Heinonen}, it follows that $H^2(\Om; w)$, $H^1(\Om; w)$, and $\wh H^1(\Om; w)$ are Hilbert spaces.

\begin{lemma}\label{12.01.L1}
	We have $\wh H^1(\Om;w) = H^1(\Om;w)$.
\end{lemma}

\begin{proof}
	Since $H^1(\Om;w)\s \wh H^1(\Om;w)$, we only need to show that $C^\iy(\ol\Om)$ is dense in $\wh H^1(\Om;w)$. 
	
	Let $\wh u\in \wh H^1(\Om;w)$ and fix $\e > 0$. For each $\de\in (0,\f{1}{4})$, define 
	\begin{equation*}
		u_\de(x_1,x_2)=
		\begin{cases}
			\wh u(x_1,x_2), &x_1\in (0,1),\, x_2\in [\de,1),\\
			\wh u(x_1,2\de-x_2), & x_1\in (0,1),\, x_2\in (0,\de). 
		\end{cases}
	\end{equation*}
	Note that $\wh u \in H^1((0,1)\times (\de,1))$ because $w(x) = x_2^\al \ge \de^\al > 0$ on $(0,1)\times (\de,1)$. Since $u_\de$ is obtained by an even reflection of $\wh u$ across $\{x_2 = \de\}$ (and $2\de < \f{1}{2} < 1$), we have $u_\de \in H^1(\Om)$, and a change of variables $s = 2\de - x_2$ gives
	\begin{equation*}
		\begin{split}
			\int_\Om |\nabla u_\de|^2\df x
			&= \int_0^1 \int_\de^1 |\nabla \wh u(x_1,x_2)|^2 \df x_2 \df x_1 + \int_0^1 \int_0^\de |\nabla \wh u(x_1,2\de-x_2)|^2 \df x_2 \df x_1 \\
			&= \int_0^1 \int_\de^1 |\nabla \wh u(x_1,x_2)|^2 \df x_2 \df x_1 + \int_0^1 \int_\de^{2\de} |\nabla \wh u(x_1,s)|^2 \df s \df x_1 \\
			&\le 2 \int_0^1 \int_\de^1 |\nabla \wh u(x_1,x_2)|^2 \df x_2 \df x_1 \le \f{2}{\de^\al} \int_0^1 \int_\de^1 |\nabla \wh u(x_1,x_2)|^2 x_2^\al \df x_2 \df x_1 < +\iy.
		\end{split}
	\end{equation*}
	
	Next, we verify that $u_\de \to \wh u$ in $\wh H^1(\Om;w)$ as $\de \to 0^+$. Observe that $u_\de - \wh u = 0$ on $(0,1)\times [\de,1)$. For the $L^2(\Om)$-norm, we have
	\begin{equation*}
		\begin{split}
			\int_\Om |u_\de - \wh u|^2 \df x 
			&= \int_0^1 \int_0^\de |\wh u(x_1,2\de-x_2) - \wh u(x_1,x_2)|^2 \df x_2 \df x_1 \\
			&\le 2 \int_0^1 \int_\de^{2\de} |\wh u(x_1,s)|^2 \df s \df x_1 + 2 \int_0^1 \int_0^\de |\wh u(x_1,x_2)|^2 \df x_2 \df x_1 \to 0
		\end{split}
	\end{equation*}
	as $\de \to 0^+$, by the absolute continuity of the Lebesgue integral since $\wh u \in L^2(\Om)$. Similarly, for the weighted gradient term, noting that $x_2^\al < (2\de - x_2)^\al$ for $x_2 \in (0,\de)$, we obtain
	\begin{equation*}
		\begin{split}
			&\int_\Om |\nabla u_\de - \nabla \wh u|^2 x_2^\al \df x \\
			&= \int_0^1 \int_0^\de |\nabla u_\de(x_1,x_2) - \nabla \wh u(x_1,x_2)|^2 x_2^\al \df x_2 \df x_1 \\
			&\le 2 \int_0^1 \int_0^\de |\nabla \wh u(x_1,2\de-x_2)|^2 (2\de-x_2)^\al \df x_2 \df x_1 + 2 \int_0^1 \int_0^\de |\nabla \wh u(x_1,x_2)|^2 x_2^\al \df x_2 \df x_1 \\
			&= 2 \int_0^1 \int_\de^{2\de} |\nabla \wh u(x_1,s)|^2 s^\al \df s \df x_1 + 2 \int_0^1 \int_0^\de |\nabla \wh u(x_1,x_2)|^2 x_2^\al \df x_2 \df x_1 \to 0
		\end{split}
	\end{equation*}
	as $\de \to 0^+$, again by the absolute continuity of the Lebesgue integral since $|\nabla \wh u|^2 w \in L^1(\Om)$. Thus, there exists $\de_0 \in (0,\f{1}{4})$ such that
	\begin{equation*}
		\|u_{\de_0} - \wh u\|_{\wh H^1(\Om;w)} < \f{\e}{2}.
	\end{equation*}
	
	Finally, since $u_{\de_0} \in H^1(\Om)$ and $C^\iy(\ol\Om)$ is dense in $H^1(\Om)$, there exists $\varphi \in C^\iy(\ol\Om)$ such that $\|\varphi - u_{\de_0}\|_{H^1(\Om)} < \f{\e}{2}$. Because $w(x) = x_2^\al \le 1$ on $\Om$, we have $\|\varphi - u_{\de_0}\|_{\wh H^1(\Om;w)} \le \|\varphi - u_{\de_0}\|_{H^1(\Om)} < \f{\e}{2}$. By the triangle inequality,
	\begin{equation*}
		\|\varphi - \wh u\|_{\wh H^1(\Om;w)} \le \|\varphi - u_{\de_0}\|_{\wh H^1(\Om;w)} + \|u_{\de_0} - \wh u\|_{\wh H^1(\Om;w)} < \e,
	\end{equation*}
	which proves that $C^\iy(\ol\Om)$ is dense in $\wh H^1(\Om;w)$. We prove the lemma. 
\end{proof}

\subsection{Trace}\label{S2.2}

\begin{lemma}\label{10.05.L1}
	Let $\de \in (0, \f{1}{4})$. Then the trace operator
	\begin{equation*}
		T^\de \colon H^1(\Om; w) \to L^2(\pt\Om \cap \{x_2 > \de\})
	\end{equation*}
	is well-defined as a bounded linear operator, satisfying
	\begin{equation*}
		T^\de u = u  \text{ on } \pt\Om \cap \{x_2 > \de\}
	\end{equation*}
	for every $u \in C^\iy(\ol\Om)$.
\end{lemma}

\begin{proof}
	Note that $\pt\Om \cap \{x_2 > \de\}$ consists of $\Ga_1^0 \cap \{x_2 > \de\}$, $\Ga_1^1 \cap \{x_2 > \de\}$, and $\Ga_2^1$. We only prove the trace estimate on $\Ga_1^0 \cap \{x_2 > \de\}$, as the estimates on $\Ga_1^1 \cap \{x_2 > \de\}$ and $\Ga_2^1$ follow by similar arguments.
	
	Choose a cut-off function $\xi = \xi(x_2) \in C^\iy(\mathbb{R})$ with $0 \leq \xi \leq 1$ such that
	\begin{equation*}
		\xi(x_2) = 0 \text{ for } x_2 \le \f{1}{2}\de, \quad \xi(x_2) = 1 \text{ for } x_2 \ge \de.
	\end{equation*}
	Choose another cut-off function $\zeta = \zeta(x_1) \in C^\iy(\mathbb{R})$ with $0 \leq \zeta \leq 1$ such that
	\begin{equation*}
		\zeta(x_1) = 1 \text{ for } x_1 \leq \f{1}{4}, \quad \zeta(x_1) = 0 \text{ for } x_1 \geq \f{1}{2},  \text{ and } |\zeta'| \leq C,
	\end{equation*}
	where $C > 0$ is an absolute constant. Then, for each $u \in C^\iy(\ol\Om)$, using the fundamental theorem of calculus along $x_1$ and Young's inequality, we obtain
	\begin{equation*}
		\begin{split}
			\int_{\Ga_1^0} u^2 \xi \, \df S &= \int_{\Ga_1^0} u^2 \zeta \xi \, \df S = -\int_{\Om} \pt_{x_1}(u^2 \zeta \xi) \, \df x= -\int_{\Om} \zeta' u^2 \xi \, \df x - 2\int_{\Om} \zeta u (\pt_{x_1} u) \xi \, \df x \\
			&\leq C \int_{(\f{1}{4}, \f{1}{2}) \times (0,1)} u^2 \xi \, \df x + \int_{\Om} \zeta u^2 \xi x_2^{-\al} \, \df x + \int_{\Om} \zeta x_2^\al (\pt_{x_1} u)^2 \xi \, \df x \\
			&\leq C \int_{(\f{1}{4}, \f{1}{2}) \times (0,1)} u^2 \, \df x + \left(\f{\de}{2}\right)^{-\al} \int_{\Om} u^2 \, \df x + \int_{\Om} x_2^\al (\pt_{x_1} u)^2 \, \df x.
		\end{split}
	\end{equation*}
	Since $\xi = 1$ on $\Ga_1^0 \cap \{x_2 > \de\}$ and $\xi \ge 0$, it follows that
	\begin{equation}\label{12.01.4}
		\int_{\Ga_1^0 \cap \{x_2 > \de\}} u^2 \, \df S \leq C(1 + \de^{-\al}) \|u\|_{H^1(\Om;w)}^2,
	\end{equation}
	where $C > 0$ depends only on $\al$. Combining \eqref{12.01.4} with the analogous estimates on $\Ga_1^1 \cap \{x_2 > \de\}$ and $\Ga_2^1$, we conclude that $\|u\|_{L^2(\pt\Om \cap \{x_2 > \de\})} \le C_\de \|u\|_{H^1(\Om;w)}$ for all $u \in C^\iy(\ol\Om)$. By the density of $C^\iy(\ol\Om)$ in $H^1(\Om;w)$ (see \eqref{12.01.2}), the trace operator extends uniquely to a bounded linear operator $T^\de \colon H^1(\Om;w) \to L^2(\pt\Om \cap \{x_2 > \de\})$. This shows the lemma. 
\end{proof}

\begin{lemma}\label{12.02.L1}
	Let $\al=1$. There exists a constant $C > 0$ such that for every $u \in H^1(\Om;w)$,
	\begin{equation*}
		\|Tu\|_{L^2(\Ga)} \le C\|u\|_{H^1(\Om;w)}. 
	\end{equation*}
\end{lemma}

\begin{proof}
	By Lemma~\ref{12.01.L1} and a standard density argument, it suffices to establish the desired estimate for $u \in C^\iy(\ol\Om)$ (with $Tu = u|_{\Ga}$). Recall that $\Ga = \Ga_1^0 \cup \Ga_1^1 \cup \Ga_2^1$ up to corner points.

	{\it Step 1}.  Estimate on $\Ga_1^0 = \{0\} \ts (0,1)$.
	
	Choose a cut-off function $\zeta = \zeta(x_2) \in C^\iy(\R)$ satisfying $0 \le \zeta \le 1$, $\zeta = 1$ on $(-\iy, \f{1}{2})$, and $\zeta = 0$ on $(\f{3}{4}, +\iy)$. Set $v = \zeta u$, denote $\triangle = \{0 < x_1 < x_2 < 1\}$, and define
	\begin{equation*}
		I = \int_\triangle x_2^{-1} v^2 \, \df x, \quad E = \int_\triangle x_2 |\nabla v|^2 \, \df x, \quad F(x) = (x_2^{-1}x_1, 1) \text{ for } x \in \triangle.
	\end{equation*}
	Clearly, $\Div F = x_2^{-1}$ and $|F|^2 = x_2^{-2}x_1^2 + 1 \le 2$ on $\triangle$. Notice that on the three edges of the Lipschitz domain $\triangle$: $F \cdot \nu = 0$ on $\{x_1 = 0, 0 < x_2 < 1\}$ (where $\nu = (-1,0)$), $F \cdot \nu = 0$ on $\{x_1 = x_2, 0 < x_1 < 1\}$ (where $\nu = \f{1}{\sqrt{2}}(1,-1)$), and $v = 0$ on $\{x_2 = 1, 0 < x_1 < 1\}$. Applying the divergence theorem to $v^2 F$ on $\triangle$, we obtain
	\begin{equation*}
		I = \int_\triangle v^2 \Div F \, \df x = -2\int_\triangle v F \cdot \nabla v \, \df x \le 2\int_\triangle \left(x_2^{-\f{1}{2}}|v|\right)\left(|F| x_2^\f{1}{2}|\nabla v|\right) \df x \le 2\sqrt{2}\, I^\f{1}{2} E^{\f{1}{2}},
	\end{equation*}
	which implies $I \le 8E$.
	
	Next, for any $0 < s < x_2 < 1$, writing $v(0,x_2) = v(s,x_2) - \int_0^s \pt_{x_1}v(\tau,x_2)\,\df \tau$ and using $(a+b)^2 \le 2a^2 + 2b^2$ along with Cauchy-Schwarz's inequality, we get
	\begin{equation*} 
		|v(0,x_2)|^2 \le 2|v(s,x_2)|^2 + 2s\int_0^s |\pt_{x_1}v(\tau,x_2)|^2 \, \df \tau \le 2|v(s,x_2)|^2 + 2x_2\int_0^{x_2} |\pt_{x_1}v(\tau,x_2)|^2 \, \df \tau.
	\end{equation*}
	Integrating with respect to $s$ over $(0, x_2)$ and dividing by $x_2$ yields
	\begin{equation*} 
		|v(0,x_2)|^2 \le 2x_2^{-1}\int_0^{x_2} |v(s,x_2)|^2 \, \df s + 2x_2\int_0^{x_2} |\pt_{x_1}v(\tau,x_2)|^2 \, \df \tau.
	\end{equation*}
	Integrating this inequality with respect to $x_2$ over $(0,1)$ and using $I \le 8E$, we deduce that
	\begin{equation*}
		\int_0^1 |v(0,x_2)|^2 \, \df x_2 \le 2I + 2E \le 18E \le 18\int_\Om x_2 |\nabla(\zeta u)|^2 \, \df x \le C\|u\|_{H^1(\Om;w)}^2,
	\end{equation*}
	where we used $|\nabla(\zeta u)|^2 \le 2\zeta^2|\nabla u|^2 + 2|\zeta'|^2 u^2$ and $x_2 \le 1$ on $\Om$. Since $u = v$ on $\{0\} \ts (0, \f{1}{2})$, this gives
	\begin{equation*}
		\int_0^{\f{1}{2}} |u(0,x_2)|^2 \, \df x_2 \le C\|u\|_{H^1(\Om;w)}^2.
	\end{equation*}
	On the other hand, on the upper subdomain $\Om_+ = (0,1) \ts (\f{1}{4}, 1)$, the weight satisfies $w(x) = x_2 \ge \f{1}{4}$, so $\|u\|_{H^1(\Om_+)} \le 2\|u\|_{H^1(\Om;w)}$. By the standard trace theorem on $\Om_+$, we have
	\begin{equation*}
		\int_{\f{1}{2}}^1 |u(0,x_2)|^2 \, \df x_2 + \int_0^1 |u(x_1,1)|^2 \, \df x_1 \le C\|u\|_{H^1(\Om_+)}^2 \le C\|u\|_{H^1(\Om;w)}^2.
	\end{equation*}
	Combining the above two estimates yields $\|u\|_{L^2(\Ga_1^0 \cup \Ga_2^1)} \le C\|u\|_{H^1(\Om;w)}$.
	
	{\it Step 2}. Estimate on $\Ga_1^1 = \{1\} \ts (0,1)$.
	
	Applying the result of Step 1 to the reflected function $\wt u(x_1, x_2) = u(1 - x_1, x_2) \in C^\iy(\ol\Om)$ immediately yields
	\begin{equation*}
		\|u\|_{L^2(\Ga_1^1)} = \|\wt u\|_{L^2(\Ga_1^0)} \le C\|\wt u\|_{H^1(\Om;w)} = C\|u\|_{H^1(\Om;w)}.
	\end{equation*}
	
	Summing the estimates over $\Ga_1^0$, $\Ga_1^1$, and $\Ga_2^1$, we conclude that $\|Tu\|_{L^2(\Ga)} \le C\|u\|_{H^1(\Om;w)}$. This completes the proof.
\end{proof}

\begin{remark}\label{12.02.R2}
	Lemma~\ref{12.02.L1} does not hold for $\al \in (1,2)$. 
	
	To see this, fix $\be \in (\f{1}{2}, \f{\al}{2})$. Choose $\phi \in C^\iy([0,+\iy))$ such that $\phi(0) = 1$ and $\supp \phi \s [0,2)$, and choose $\zeta \in C^\iy(\R)$ with $0 \le \zeta \le 1$ such that $\zeta = 1$ on $(-\iy, \f{1}{8})$ and $\zeta = 0$ on $(\f{1}{4}, +\iy)$. Define
	\begin{equation}\label{12.02.1}
		u(x_1, x_2) = \zeta(x_2) x_2^{-\be} \phi(x_1 x_2^{-1}), \text{ for } x = (x_1, x_2) \in \Om.
	\end{equation}
	Then $\supp u \s \{x \in \ol\Om \colon x_1 \le 2x_2,\ x_2 \le \f{1}{4}\}$, and direct differentiation gives $|u(x)| \le C x_2^{-\be}$ and $|\nabla u(x)| \le C x_2^{-\be-1}$ for all $x \in \Om$. Therefore,
	\begin{equation*}
		\int_\Om |u|^2 \, \df x \le C\int_0^{\f{1}{4}} x_2^{1-2\be} \, \df x_2 < +\iy, \quad \int_\Om x_2^\al |\nabla u|^2 \, \df x \le C\int_0^{\f{1}{4}} x_2^{\al-2\be-1} \, \df x_2 < +\iy,
	\end{equation*}
	since $1 - 2\be > -1$ (as $\be < \f{\al}{2} < 1$) and $\al - 2\be - 1 > -1$ (as $\be < \f{\al}{2}$). 
	
	To verify that $u \in H^1(\Om;w)$, for each $\de \in (0, \f{1}{16})$, choose $\theta_\de \in C^\iy(\R)$ with $0 \le \theta_\de \le 1$ such that $\theta_\de = 0$ on $(-\iy, \de)$, $\theta_\de = 1$ on $(2\de, +\iy)$, and $|\theta_\de'| \le C\de^{-1}$ for some constant $C > 0$ independent of $\de$. Then $\theta_\de u \in C^\iy(\ol\Om)$, and
	\begin{equation*}
		\|\theta_\de u - u\|_{ H^1(\Om;w)}^2 \le C\left(\de^{2-2\be} + \de^{\al-2\be}\right) \ra 0  \text{ as } \de \ra 0^+,
	\end{equation*}
	because $\be < \f{\al}{2} < 1$. Hence $u \in H^1(\Om;w)$.
	
	On the other hand, on $\Ga_1^0 \cap \{x_2 > \eta\}$ for any $\eta \in (0, \f{1}{8})$, the weight $w(x) = x_2^\al$ is uniformly positive and $u = \theta_\de u$ for $0 < \de < \f{\eta}{2}$, so the classical trace satisfies $Tu(0, x_2) = u(0, x_2) = \zeta(x_2)x_2^{-\be}$ for a.e.~$x_2 \in (0,1)$. Since $\be > \f{1}{2}$, we obtain
	\begin{equation*}
		\|Tu\|_{L^2(\Ga)}^2 \ge \int_0^{\f{1}{8}} |Tu(0, x_2)|^2 \, \df x_2 = \int_0^{\f{1}{8}} x_2^{-2\be} \, \df x_2 = +\iy,
	\end{equation*}
	and similarly, $\|(\theta_\de u)|_\Ga\|_{L^2(\Ga)}^2 \ge \int_{2\de}^{\f{1}{8}} x_2^{-2\be} \, \df x_2 \ra +\iy$ as $\de \ra 0^+$. This shows that $Tu \notin L^2(\Ga)$ and the trace inequality in Lemma~\ref{12.02.L1} fails for $\al \in (1,2)$.
\end{remark}

\subsection{Trace zero}\label{S2.3}

Now, define
\begin{equation*}
	\mcD_\Ga(\ol\Om) = \left\{ u \in C^\iy(\ol\Om) \colon
	\begin{array}{lll}
		\text{for each } \e \in (0,\f{1}{4}), \text{ there exists } \de = \de(u,\e) \in (0, \f{1}{4}) \text{ such that} \\
		(\supp u) \cap \{x=(x_1,x_2) \in \Om \colon x_2 > \e\} \s (\de, 1-\de) \ts (\e, 1-\de)
	\end{array}\!\!
	\right\},
\end{equation*}
and
\begin{equation*}
	H_\Ga^1(\Om;w) = \text{the closure of } \mcD_\Ga(\ol\Om) \text{ in } H^1(\Om;w).
\end{equation*}

\begin{remark}\label{12.02.R1}
	Note that $\Ga = \pt\Om - \Ga_2^0$ and $\Ga_2^0 = [0,1] \ts \{0\}$. It is easily verified that  
	\begin{equation*}
		\mcD_\Ga(\ol\Om) = \left\{ u \in C^\iy(\ol\Om) \colon (\supp u) \cap \Ga = \es \right\}. 
	\end{equation*}
\end{remark}

\begin{lemma}\label{12.01.L2}
	The space $\mcD(\Om)$ is dense in $H_\Ga^1(\Om;w)$.
\end{lemma}

\begin{proof}
	Since $\mcD(\Om) \s \mcD_\Ga(\ol\Om)$ and $H_\Ga^1(\Om;w)$ is the closure of $\mcD_\Ga(\ol\Om)$ in $H^1(\Om;w)$, it suffices to show that for every $u \in \mcD_\Ga(\ol\Om)$, there exists a sequence $\{u_n\}_{n=2}^\iy \s \mcD(\Om)$ such that $u_n \to u$ in $H^1(\Om;w)$ as $n \to \iy$.
	
	Let $u \in \mcD_\Ga(\ol\Om)$ be fixed. For each $\de \in (0, \f{1}{4})$, when $\al \in (1, 2)$, define a Lipschitz cut-off function 
	\begin{equation*}
		\zeta_\de(x_2) =
		\begin{cases}
			0, & x_2 \in (0, \de], \\
			\de^{-1}(x_2 - \de), & x_2 \in (\de, 2\de), \\
			1, & x_2 \in [2\de, 1).
		\end{cases}
	\end{equation*}
	By the definition of $\mcD_\Ga(\ol\Om)$ (with $\e = \f{\de}{2}$), $\supp(\zeta_\de u)$ is a compact subset of $\Om$, so $\zeta_\de u \in C_0^{0,1}(\Om) \s H_0^1(\Om)$. Using $\nabla(\zeta_\de u - u) = (\zeta_\de - 1)\nabla u + u\nabla\zeta_\de$ and $(a+b)^2 \le 2a^2 + 2b^2$, we have
	\begin{equation*}
		\begin{split} 
			\|\zeta_\de u - u\|_{H^1(\Om;w)}^2
			&\le \int_\Om (1 - \zeta_\de)^2 u^2 \, \df x + 2\int_\Om (1 - \zeta_\de)^2 |\nabla u|^2 w \, \df x + 2\int_\Om |\zeta_\de'|^2 u^2 w \, \df x \\
			&\le 2\int_0^1 \int_0^{2\de} \left(u^2 + |\nabla u|^2 w\right) \df x_2 \, \df x_1 + 2\|u\|_{L^\iy(\Om)}^2 \de^{-2} \int_\de^{2\de} x_2^\al \, \df x_2 \\
			&\le 2\int_0^1 \int_0^{2\de} \left(u^2 + |\nabla u|^2 w\right) \df x_2 \, \df x_1 + C\|u\|_{L^\iy(\Om)}^2 \de^{\al-1} \to 0  \text{ as } \de \to 0^+,
		\end{split} 
	\end{equation*}
	where $C = \frac{2(2^{\alpha+1}-1)}{\alpha+1}$ and we used $\alpha > 1$.
	
	When $\al = 1$, for each $\de \in (0, \f{1}{4})$, we define a logarithmic cut-off function 
	\begin{equation*}
		\zeta_\de(x_2) =
		\begin{cases}
			0, & x_2 \in (0, \de^2], \\
			\f{\log x_2 - 2\log \de}{-\log \de}, & x_2 \in (\de^2, \de), \\
			1, & x_2 \in [\de, 1).
		\end{cases}
	\end{equation*}
	Again, $\zeta_\de u \in C_0^{0,1}(\Om) \s H_0^1(\Om)$, and noting that $|\zeta_\de'(x_2)| = \f{1}{x_2 |\log \de|}$ for $x_2 \in (\de^2, \de)$, we obtain
	\begin{equation*}
		\begin{split}
			\|\zeta_\de u - u\|_{H^1(\Om;w)}^2
			&\le \int_\Om (1 - \zeta_\de)^2 u^2 \, \df x + 2\int_\Om (1 - \zeta_\de)^2 |\nabla u|^2 w \, \df x + 2\int_\Om |\zeta_\de'|^2 u^2 x_2 \, \df x \\
			&\le 2\int_0^1 \int_0^\de \left(u^2 + |\nabla u|^2 x_2\right) \df x_2 \, \df x_1 + \f{2\|u\|_{L^\iy(\Om)}^2}{(\log \de)^2} \int_{\de^2}^\de \f{1}{x_2} \, \df x_2 \\
			&= 2\int_0^1 \int_0^\de \left(u^2 + |\nabla u|^2 x_2\right) \df x_2 \, \df x_1 + \f{2\|u\|_{L^\iy(\Om)}^2}{|\log \de|} \to 0  \text{ as } \de \to 0^+.
		\end{split}
	\end{equation*}
	
	Finally, for each integer $n \ge 2$, choose $\de_n \in (0, \f{1}{4})$ sufficiently small such that $\|\zeta_{\de_n} u - u\|_{H^1(\Om;w)} < \f{1}{2n}$. Since $\zeta_{\de_n} u \in C_0^{0,1}(\Om) \s H_0^1(\Om)$ has compact support in $\Om$, by standard mollification there exists $u_n \in \mcD(\Om)$ such that $\|u_n - \zeta_{\de_n} u\|_{H^1(\Om)} < \f{1}{2n}$. Because $w(x) = x_2^\al \le 1$ on $\Om$, we have $\|u_n - \zeta_{\de_n} u\|_{H^1(\Om;w)} \le \|u_n - \zeta_{\de_n} u\|_{H^1(\Om)} < \f{1}{2n}$, and hence
	\begin{equation*}
		\|u_n - u\|_{H^1(\Om;w)} \le \|u_n - \zeta_{\de_n} u\|_{H^1(\Om;w)} + \|\zeta_{\de_n} u - u\|_{H^1(\Om;w)} < \f{1}{n} \to 0 \text{ as } n \to \iy.
	\end{equation*}
	This completes the proof.
\end{proof}

\begin{lemma}\label{12.01.L4}
	Let $\al \in [1,2)$. Then 
	\begin{equation}\label{12.01.6}
		H_\Ga^1(\Om;w) = \left\{ u \in H^1(\Om;w) \colon Tu = 0 \text{ a.e.~on } \Ga \right\}. 
	\end{equation}
\end{lemma}

\begin{proof}
	Denote the right-hand side of \eqref{12.01.6} by $\mcH_\Ga^1(\Om;w)$. 
	
	By Lemma~\ref{10.05.L1}, we immediately obtain $H_\Ga^1(\Om;w) \s \mcH_\Ga^1(\Om;w)$. 
	
	To prove the reverse inclusion, let $u \in \mcH_\Ga^1(\Om;w)$, i.e., $u \in H^1(\Om;w)$ with $u \in \ker T$. For each $M > 0$, consider the truncation $u_M = \max\{-M, \min\{u, M\}\}$. By standard properties of weighted Sobolev spaces (see, e.g., \cite{Heinonen}), $u_M \in H^1(\Om;w) \cap L^\iy(\Om)$, $u_M \in \ker T$, and $u_M \ra u$ strongly in $H^1(\Om;w)$ as $M \ra \iy$. Since $H_\Ga^1(\Om;w)$ is closed in $H^1(\Om;w)$, it suffices to show that $u_M \in H_\Ga^1(\Om;w)$ for every $M > 0$.
	
	Fix $M > 0$ and take the cut-off function $\zeta_\de$ as in the proof of Lemma~\ref{12.01.L2}. Since $\zeta_\de$ vanishes near $\Ga_2^0$ (where $w$ degenerates), we have $\zeta_\de u_M \in H^1(\Om)$ with trace zero on $\pt\Om = \Ga \cup \Ga_2^0$, so $\zeta_\de u_M \in H_0^1(\Om) \s H_\Ga^1(\Om;w)$. Moreover, since $u_M \in L^\iy(\Om)$, the exact same estimates as in the proof of Lemma~\ref{12.01.L2} yield $\zeta_\de u_M \ra u_M$ strongly in $H^1(\Om;w)$ as $\de \ra 0^+$. By the closedness of $H_\Ga^1(\Om;w)$, we deduce that $u_M \in H_\Ga^1(\Om;w)$, which completes the proof.
\end{proof}

\begin{remark}\label{12.02.R3}
	When $\al \in [1,2)$, functions in $H_\Ga^1(\Om;w)$ do not admit a well-defined classical trace on $\Ga_2^0$. 
	
	To see this, let $\vp = \vp(x_1) \in C_0^\iy(0,1)$ be such that $\|\vp\|_{L^2(0,1)} = 1$. For each $\de \in (0, \f{1}{4})$, by mollifying the cut-off functions $1 - \zeta_\de$ constructed in the proof of Lemma~\ref{12.01.L2} (namely, the linear cut-off for $\al \in (1,2)$ and the logarithmic cut-off for $\al = 1$), we can choose $\eta_\de = \eta_\de(x_2) \in C^\iy([0,1])$ satisfying
	\begin{equation*}
		\eta_\de = 1 \text{ near } x_2 = 0, \quad \eta_\de = 0 \text{ near } x_2 = 1, \quad \lim_{\de \ra 0^+} \left( \int_0^1 \eta_\de^2 \, \df x_2 + \int_0^1 x_2^\al |\eta_\de'|^2 \, \df x_2 \right) = 0.
	\end{equation*}
	Define $u_\de(x_1, x_2) = \vp(x_1)\eta_\de(x_2)$ for $(x_1, x_2) \in \ol\Om$. Clearly, $u_\de \in \mcD_\Ga(\ol\Om) \s H_\Ga^1(\Om;w)$, and since $x_2^\al \le 1$ on $(0,1)$, we have
	\begin{equation*}
		\|u_\de\|_{H^1(\Om;w)}^2 = \|\vp\|_{L^2(0,1)}^2 \left( \int_0^1 \eta_\de^2 \, \df x_2 + \int_0^1 x_2^\al |\eta_\de'|^2 \, \df x_2 \right) + \|\vp'\|_{L^2(0,1)}^2 \int_0^1 x_2^\al \eta_\de^2 \, \df x_2 \ra 0
	\end{equation*}
	as $\de\ra 0^+$. 
	However, $u_\de(x_1, 0) = \vp(x_1)$ for all $x_1 \in (0,1)$, so $\|u_\de|_{\Ga_2^0}\|_{L^2(\Ga_2^0)} = \|\vp\|_{L^2(0,1)} = 1$ for every $\de \in (0, \f{1}{4})$. Consequently, the trace operator cannot be continuously extended from $\mcD_\Ga(\ol\Om)$ to $H_\Ga^1(\Om;w)$ on $\Ga_2^0$.
\end{remark}

\subsection{Hardy's inequality}\label{S2.4}

\begin{lemma}[Hardy-type inequalities,\cite{Araruna,Cannarsa,Yang11}]\label{01.28.L3}
	Let $\al \in [1, 2)$ and $w(x) = x_2^\al$.
	
	\noindent (i) If $\al \in (1, 2)$, then 
	\begin{equation*}
		\int_\Om x_2^{\al - 2} u^2 \, \df x \leq \f{4}{(\al-1)^2} \int_\Om x_2^\al \left|\f{\pt u}{\pt x_2}\right|^2 \, \df x, \text{ for all } u \in H_\Ga^1(\Om; w).
	\end{equation*}
	
	\noindent (ii) If $\al = 1$, then 
	\begin{equation*}
		\int_\Om u^2 \, \df x \leq 4 \int_\Om x_2 \left|\f{\pt u}{\pt x_2}\right|^2 \, \df x, \text{ for all } u \in H_\Ga^1(\Om; w).
	\end{equation*}
	Moreover, for every $\beta > 0$ and $\lambda > 0$, there exists a constant $C(\beta, \lambda) > 0$ depending only on $\beta$ and $\lambda$ such that
	\begin{equation}\label{12.01.5}
		\begin{split}
			\lambda \int_\Om x_2^{-1+\beta} u^2 \, \df x 
			&\leq C \int_\Om x_2 \left|\f{\pt u}{\pt x_2}\right|^2 \, \df x + C(\beta, \lambda) \int_\Om u^2 \, \df x \\
			&\leq C(\beta, \lambda) \int_\Om x_2 \left|\f{\pt u}{\pt x_2}\right|^2 \, \df x, \text{ for all } u \in H_\Ga^1(\Om; w),
		\end{split}
	\end{equation}
	where $C > 0$ is an absolute constant. 
\end{lemma}

\begin{remark}\label{10.07.R1}
	From Lemma~\ref{01.28.L3} and the fact that $x_2^{2-\al} \leq 1$ on $\Om$ for $\al \in (1,2)$, we immediately obtain the weighted Poincar\'e inequality
	\begin{equation*}
		\begin{split}
			\int_\Om u^2 \, \df x 
			&\leq \begin{cases}
				\int_\Om x_2^{\al-2} u^2 \, \df x, &\text{if } \al \in (1,2), \\[2mm]
				\int_\Om x_2^{-\f{1}{2}}u^2 \, \df x, &\text{if } \al = 1
			\end{cases} \\
			&\leq C_P \int_\Om x_2^\al \left|\f{\pt u}{\pt x_2}\right|^2 \df x \leq C_P \int_\Om w \nabla u \cdot \nabla u \, \df x, \text{ for all } u \in H_\Ga^1(\Om; w),
		\end{split}
	\end{equation*}
	where $C_P = \f{4}{(\al-1)^2}$ for $\al \in (1,2)$ and $C_P = 4$ for $\al = 1$. Consequently, we may equip $H_\Ga^1(\Om; w)$ with the equivalent inner product and norm, still denoted by
	\begin{equation*}
		(u, v)_{H_\Ga^1(\Om; w)} = \int_\Om w \nabla u \cdot \nabla v \, \df x, \quad \|u\|_{H_\Ga^1(\Om; w)} = \left((u, u)_{H_\Ga^1(\Om; w)}\right)^{\f{1}{2}},
	\end{equation*}
	which are equivalent to the original ones induced by \eqref{12.01.3}. Throughout the remainder of this paper, we will endow $H_\Ga^1(\Om; w)$ with this equivalent inner product and norm.
\end{remark}

\begin{lemma}[\cite{Araruna,Cannarsa,Yang11}]\label{12.01.L3}
	The embedding $H_\Ga^1(\Om;w)\hra L^2(\Om)$ is compact. 
\end{lemma}

\subsection{Green's formula and Neumann boundary condition}\label{S2.5}

\begin{remark}\label{12.02.R4}
	Assume that $\al \in [1,2)$ and let $u \in H^2(\Om;w)$ with $\mcA u = f \in L^2(\Om)$. By the definition of the distributional divergence, we have
	\begin{equation*}
		\int_\Om w\nabla u \cdot \nabla v \, \df x = \int_\Om f v \, \df x, \text{ for all } v \in C_0^\iy(\Om). 
	\end{equation*}
	Since $u \in H^1(\Om;w)$ and $f \in L^2(\Om)$, both sides are continuous linear functionals of $v$ with respect to the $H^1(\Om;w)$-norm. Applying the density result in Lemma~\ref{12.01.L2}, we immediately obtain
	\begin{equation*}
		\int_\Om w\nabla u \cdot \nabla v \, \df x = \int_\Om f v \, \df x, \text{ for all } v \in H_\Ga^1(\Om;w). 
	\end{equation*}
	This yields the desired Green's formula without any boundary integral on $\Ga_2^0$, showing that the weighted Neumann boundary condition $x_2^\al \frac{\pt u}{\pt \nu} = 0$ on $\Ga_2^0$ is implicitly satisfied in the weak sense for every $u \in H^2(\Om;w)$.
\end{remark}

\begin{theorem}[Green's formula and Neumann boundary condition]\label{12.02.T1}
	Let $\al \in [1,2)$. For every $u \in H^2(\Om;w)$, the following assertions hold:
	
	(i) \textup{(Green's formula)} For all $v \in H_\Ga^1(\Om;w)$, we have
		\begin{equation}\label{12.02.2}
			\int_\Om (\mcA u) v \, \df x = \int_\Om w \nabla u \cdot \nabla v \, \df x.
		\end{equation}
		
		(ii) \textup{(Weighted Neumann boundary condition on $\Ga_2^0$)} The conormal derivative satisfies $\f{\pt u}{\pt \nu_w} := w \f{\pt u}{\pt \nu} = 0$ on $\Ga_2^0$ in the weak sense that
		\begin{equation}\label{12.02.3}
			\lim_{\de \ra 0^+} \int_0^1 \de^\al \pt_{x_2} u(x_1, \de) \psi(x_1) \, \df x_1 = 0, \text{ for all } \psi \in C_0^\iy(0,1),
		\end{equation}
		provided additionally that $u \in H^2_{\mathrm{loc}}(\Om)$, or interpreted as the distributional limit in $\mcD'(0,1)$. 
\end{theorem}
\begin{proof}
	Let $u\in H^2(\Omega;w)$ and put $f=\mathcal A u\in L^2(\Omega)$.
	By the distributional definition of $\mathcal A$,
	\[
	\int_\Omega fv\,dx=\int_\Omega w\nabla u\cdot\nabla v\,dx
	\qquad(v\in C_0^\infty(\Omega)).
	\]
	Both sides are continuous with respect to the $H^1(\Omega;w)$ norm.
	Lemma~\ref{12.01.L2} therefore extends this identity to every
	$v\in H_\Gamma^1(\Omega;w)$, proving \eqref{12.02.2}.
	
	Fix $\psi\in C_0^\infty(0,1)$ and, for almost every $s\in(0,1)$, define
	\[
	q_\psi(s)=\int_0^1s^\alpha\partial_{x_2}u(x_1,s)\psi(x_1)\,dx_1.
	\]
	Since $0<w\le1$, the weighted energy estimate gives $q_\psi\in L^2(0,1)$.
	Testing $f=-\operatorname{div}(w\nabla u)$ against products of
	$\psi$ with functions in $C_0^\infty(0,1)$ shows that
	\[
	q_\psi'(s)
	=\int_0^1s^\alpha\partial_{x_1}u(x_1,s)\psi'(x_1)\,dx_1
	-\int_0^1 f(x_1,s)\psi(x_1)\,dx_1
	\quad\text{in }\mathcal D'(0,1).
	\]
	The right-hand side belongs to $L^2(0,1)$, again because $w^2\le w$.
	Consequently $q_\psi\in H^1(0,1)$ and has a continuous representative
	on $[0,1]$. Moreover, Cauchy--Schwarz's inequality yields
	\[
	\int_0^1s^{-\alpha}|q_\psi(s)|^2\,ds
	\le\|\psi\|_{L^2(0,1)}^2
	\int_\Omega x_2^\alpha|\partial_{x_2}u|^2\,dx<\infty.
	\]
	If $q_\psi(0)\ne0$, its continuity would contradict this estimate,
	since $\int_0^\epsilon s^{-\alpha}\,ds=\infty$ for $\alpha\ge1$.
	Thus $q_\psi(0)=0$ and
	\[
	\lim_{\delta\to0^+}q_\psi(\delta)=0.
	\]
	This is \eqref{12.02.3}, with the scalar flux understood through its
	continuous representative. On compact subsets of $\Omega$, ordinary
	interior elliptic regularity also gives $u\in H^2_{\mathrm{loc}}(\Omega)$,
	so this representative agrees with the usual local trace pairing.
	The proof is complete.
\end{proof}

\subsection{Mild solution}\label{S2.6}

By Lemma~\ref{12.01.L3}, the partial differential operator $\mcA$ equipped with the domain
\begin{equation}\label{11.01.3}
	D(\mcA) = H^2(\Om;w) \cap H_\Ga^1(\Om;w)
\end{equation}
is self-adjoint, positive, and has a compact resolvent on $L^2(\Om)$; hence, it possesses a discrete spectrum. Specifically, the first eigenvalue satisfies $\la_1 > C_P^{-1}$ by  Remark~\ref{10.07.R1}, and the eigenvalues (counted according to their multiplicities) can be ordered as
\begin{equation*}
	0 < \lambda_1 \leq  \lambda_2 \leq \lambda_3 \leq \cdots \to +\infty.
\end{equation*}
Denoting by $\{\Phi_n\}_{n \ge 1} \s D(\mcA)$ the corresponding orthonormal basis of eigenfunctions in $L^2(\Om)$, each eigenpair $(\la_n, \Phi_n)$ ($n \ge 1$) satisfies the eigenvalue problem
\begin{equation}\label{11.01.2}
	\begin{cases}
		\mcA \Phi_n = \la_n \Phi_n, & \text{in } \Om, \\
		\Phi_n = 0, & \text{on } \Ga, \\
		x_2^\al \f{\pt \Phi_n}{\pt\nu} = 0, & \text{on } \Ga_2^0,
	\end{cases}
\end{equation}
where the boundary condition on $\Ga_2^0$ is understood in the weak sense of Theorem~\ref{12.02.T1}.

\begin{theorem}\label{11.01.T1}
	Let $\al \in [1,2)$. The operator 
	\begin{equation*}
		-\mcA \colon D(\mcA) \ra L^2(\Om)
	\end{equation*} 
	is self-adjoint and dissipative, and thus generates an analytic contraction semigroup $\{e^{-t\mcA}\}_{t \ge 0}$ on $L^2(\Om)$. Consequently, for every $T > 0$, $y_0 \in L^2(\Om)$, and $f \in L^2(Q)$, the following assertions hold:
	
	(i) \textup{(Mild/weak solution)} Problem~\eqref{12.01.1} admits a unique mild solution 
	\begin{equation*}
		y \in C([0,T]; L^2(\Om)) \cap L^2(0,T; H_\Ga^1(\Om;w)),
	\end{equation*}
	given explicitly by Duhamel's formula
		\begin{equation*}
			y(t) = e^{-t\mcA} y_0 + \int_0^t e^{-(t-s)\mcA} \big(\chi_\om f(s)\big) \, \df s, \mbox{ for } t \in [0,T],
		\end{equation*}
		which satisfies the energy estimate
		\begin{equation*}
			\|y\|_{C([0,T]; L^2(\Om))} + \|y\|_{L^2(0,T; H_\Ga^1(\Om;w))} \le C\left(\|y_0\|_{L^2(\Om)} + \|f\|_{L^2(Q)}\right)
		\end{equation*}
		for some constant $C > 0$ independent of $T$, $y_0$, and $f$.
		
		(ii) \textup{(Strong solution)} If, in addition, $y_0 \in H_\Ga^1(\Om;w)$, then the unique solution $y$ enjoys the higher regularity
		\begin{equation*}
			y \in C([0,T]; H_\Ga^1(\Om;w)) \cap H^1(0,T; L^2(\Om)) \cap L^2(0,T; D(\mcA)),
		\end{equation*}
		satisfies \eqref{12.01.1} a.e.~in $Q$, and obeys the estimate
		\begin{equation*}
			\|y\|_{C([0,T]; H_\Ga^1(\Om;w))} + \|\pt_t y\|_{L^2(Q)} + \|\mcA y\|_{L^2(Q)} \le C\left(\|y_0\|_{H_\Ga^1(\Om;w)} + \|f\|_{L^2(Q)}\right),
		\end{equation*} 
		for some positive constant $C$ depending only on $\al$ (and independent of $T$, $y_0$, and $f$).
\end{theorem}

\begin{proof}
	We first show that $\mcA \colon D(\mcA) \ra L^2(\Om)$ is a self-adjoint, positive, $m$-accretive operator on $L^2(\Om)$. 
	
	{\it Step 1}. Semigroup generation.
	
	Clearly, $\mcD(\Om) \s D(\mcA)$, so $D(\mcA)$ is dense in $L^2(\Om)$. By Green's formula in Theorem~\ref{12.02.T1} (i), for all $u, v \in D(\mcA)$, we have
	\begin{equation*}
		(\mcA u, v)_{L^2(\Om)} = \int_\Om w\nabla u \cdot \nabla v \, \df x = (u, \mcA v)_{L^2(\Om)},
	\end{equation*}
	and in particular,
	\begin{equation}\label{12.02.5}
		(\mcA u, u)_{L^2(\Om)} = \int_\Om w|\nabla u|^2 \, \df x \ge 0.
	\end{equation}
	Hence, $\mcA$ is symmetric and accretive on $L^2(\Om)$. 
	
	Next, we verify the range condition $\mcR(I + \mcA) = L^2(\Om)$. Given any $g \in L^2(\Om)$, consider the symmetric bilinear form 
	\begin{equation*}
		a(u, v) = \int_\Om w\nabla u \cdot \nabla v \, \df x + \int_\Om uv \, \df x
	\end{equation*}
	on the Hilbert space $H_\Ga^1(\Om;w)$, which coincides with the inner product $(u, v)_{H^1(\Om;w)}$ in \eqref{12.01.3}. By the Riesz representation theorem (or the Lax-Milgram theorem), there exists a unique $u \in H_\Ga^1(\Om;w)$ such that
	\begin{equation}\label{12.02.6}
		\int_\Om w\nabla u \cdot \nabla v \, \df x + \int_\Om uv \, \df x = \int_\Om g v \, \df x, \text{ for all } v \in H_\Ga^1(\Om;w).
	\end{equation}
	Taking $v \in \mcD(\Om) \s H_\Ga^1(\Om;w)$ in \eqref{12.02.6} yields $-\Div(w\nabla u) = g - u \in L^2(\Om)$ in $\mcD'(\Om)$. Thus, $u \in H^2(\Om;w) \cap H_\Ga^1(\Om;w) = D(\mcA)$ and $(I + \mcA)u = g$. Consequently, $\mcA$ is $m$-accretive and self-adjoint on $L^2(\Om)$ (see, e.g., \cite[Proposition~7.6]{Brezis}). By the Lumer-Phillips theorem and standard analytic semigroup theory on Hilbert spaces (see, e.g., \cite[Chapter~7]{Brezis} or \cite[Chapter~3]{Pazy}), $-\mcA$ generates an analytic contraction semigroup $\{e^{-t\mcA}\}_{t \ge 0}$ on $L^2(\Om)$.
	
	{\it Step 2}. Mild and strong solutions.
	
	For $y_0 \in L^2(\Om)$ and $f \in L^2(Q)$, since $\chi_\om f \in L^2(0,T; L^2(\Om))$, standard semigroup theory ensures that problem~\eqref{12.01.1} admits a unique mild solution $y \in C([0,T]; L^2(\Om))$ given by Duhamel's formula. Moreover, since $\mcA$ is self-adjoint and positive with $D(\mcA^\f{1}{2}) = H_\Ga^1(\Om;w)$ (by \eqref{12.02.5} and the weighted Poincar\'e inequality in Remark~\ref{10.07.R1}), standard parabolic regularity for self-adjoint operators in Hilbert spaces (see, e.g., \cite[Theorem~10.9]{Brezis} or \cite[Chapter~3, Theorem~1.2]{Lions1}) directly implies that $y \in L^2(0,T; H_\Ga^1(\Om;w))$ with the energy estimate in \textup{(i)}, and that when $y_0 \in H_\Ga^1(\Om;w) = D(\mcA^\f{1}{2})$, $y$ belongs to $C([0,T]; H_\Ga^1(\Om;w)) \cap H^1(0,T; L^2(\Om)) \cap L^2(0,T; D(\mcA))$ and satisfies \eqref{12.01.1} a.e.~in $Q$ together with the estimate in \textup{(ii)}. This proves the theorem. 
\end{proof}

\section{Method of separation of variables}\label{S3}
In this section, we apply the method of separation of variables to reduce the two-dimensional equation \eqref{12.01.1} to a family of one-dimensional degenerate parabolic problems \eqref{12.02.11}, and we establish the completeness of the associated family of product eigenfunctions.

\subsection{One-dimensional cases}\label{S3.1}

Let $\La = (0,1)$ and $\La_T = \La \ts (0,T)$. We define the one-dimensional operators
\begin{equation*}
	\mcA^{(1)} u = -\pt_{x_1x_1}u  \text{ in } \La, \quad \mcA^{(2)} u = -\pt_{x_2}(x_2^\al \pt_{x_2}u) \text{ in } \La, 
\end{equation*}
so that the two-dimensional operator $\mcA$ decomposes as
\begin{equation*}
	\mcA = x_2^\al \mcA^{(1)} + \mcA^{(2)}  \text{ in } \Om. 
\end{equation*}

Furthermore, let $\{X_m\}_{m \in \N^*}$ denote the orthonormal basis of $L^2(\La)$ consisting of the eigenfunctions of $\mcA^{(1)}$ with homogeneous Dirichlet boundary conditions, explicitly given by
\begin{equation*}
	X_m(x_1) = \sqrt{2}\sin (m\pi x_1), \text{ for all } m \in \N^*. 
\end{equation*}

We define the one-dimensional weighted Sobolev space
\begin{equation*}
	H^1(\La;w) = \left\{ u \in L^2(\La) \colon \pt_{x_2}u \in L^2_{\mathrm{loc}}(\La) \text{ and } w(\pt_{x_2}u)^2 \in L^1(\La) \right\}, 
\end{equation*}
equipped with the inner product and norm
\begin{equation*}
	(u,v)_{H^1(\La;w)} = \int_\La \left[ uv + w(\pt_{x_2}u)(\pt_{x_2}v) \right] \df x_2, \quad \|u\|_{H^1(\La;w)} = (u,u)_{H^1(\La;w)}^{\f{1}{2}}. 
\end{equation*}
Next, set $C_1^\iy(\ol\La) = \left\{ u \in C^\iy(\ol\La) \colon \dist(\supp u, \{1\}) > 0 \right\}$, and define
\begin{equation*}
	H_1^1(\La;w) =\mbox{the closure of $C_1^\iy(\ol\La)$ in } H^1(\La;w),
\end{equation*}
while $H_1^{-1}(\La;w)$ denotes the dual space of $H_1^1(\La;w)$ with respect to the pivot space $L^2(\La)$. Furthermore, we introduce
\begin{equation*}
	H^2(\La;w) = \left\{ u \in H^1(\La;w) \colon \mcA^{(2)}u \in L^2(\La) \right\}, 
\end{equation*}
endowed with the inner product and norm
\begin{equation*}
	(u,v)_{H^2(\La;w)} = (u,v)_{H^1(\La;w)} + \int_\La (\mcA^{(2)}u)(\mcA^{(2)}v) \, \df x_2, \quad \|u\|_{H^2(\La;w)} = (u,u)_{H^2(\La;w)}^{\f{1}{2}}. 
\end{equation*}
Finally, we define the domain of $\mcA^{(2)}$ by
\begin{equation*}
	D(\mcA^{(2)}) = \left\{ u \in H_1^1(\La;w) \cap H^2(\La;w) \colon \lim_{x_2 \to 0^+} x_2^\al \pt_{x_2} u(x_2) = 0 \right\}.
\end{equation*}

\begin{remark}\label{12.02.R5}
	Analogous to the results in Section~\ref{S2.4}, the counterparts of Lemmas~\ref{01.28.L3} and \ref{12.01.L3}, as well as Remark~\ref{10.07.R1}, also hold for the one-dimensional space $H_1^1(\La;w)$. In particular, we equip $H_1^1(\La;w)$ with the equivalent inner product and norm
	\begin{equation*}
		(u, v)_{H_1^1(\La;w)} = \int_\La w (\pt_{x_2} u)(\pt_{x_2} v) \, \df x_2, \quad \|u\|_{H_1^1(\La;w)} = \left( (u, u)_{H_1^1(\La;w)} \right)^{\f{1}{2}}.
	\end{equation*}
\end{remark}

For each $u \in L^2(\Om)$, we expand $u$ with respect to the orthonormal basis $\{X_m\}_{m \in \N^*}$ as
\begin{equation*}
	u(x_1, x_2) = \sum_{m=1}^\iy u_m(x_2) X_m(x_1)  \text{ in } L^2(\Om),  \quad  u_m(x_2) = (u(\cdot, x_2), X_m(\cdot))_{L^2(\La)} \text{ for a.e. } x_2 \in \La.
\end{equation*}
In particular, if $u \in D(\mcA)$ (or $u \in H^2(\Om; w) \cap H_\Ga^1(\Om; w)$), then $\mcA u$ admits the series representation
\begin{equation}\label{12.02.7}
	\begin{split} 
	\mcA u(x_1, x_2) 
	&= x_2^\al \mcA^{(1)} u(x_1, x_2) + \mcA^{(2)} u(x_1, x_2) \\
	&= \sum_{m=1}^\iy \left( \mcA^{(2)} u_m(x_2) + (m\pi)^2 x_2^\al u_m(x_2) \right) X_m(x_1) \text{ in } L^2(\Om).
	\end{split} 
\end{equation}

For each $m \in \N^*$, motivated by \eqref{12.02.7}, we define the one-dimensional operator $\mcA_m^{(2)}$ by
\begin{equation}\label{12.02.8}
	\mcA_m^{(2)} v = \mcA^{(2)} v + (m\pi)^2 x_2^\al v = -\pt_{x_2}(x_2^\al \pt_{x_2} v) + (m\pi)^2 x_2^\al v  \text{ in } \La,
\end{equation}
with domain $D(\mcA_m^{(2)}) = D(\mcA^{(2)})$. Analogously to Section~\ref{S2.6}, for each $m \in \N^*$, the operator $\mcA_m^{(2)}$ possesses a discrete point spectrum
\begin{equation*}
	0 < \la_{m1} < \la_{m2} < \la_{m3} < \cdots, \quad \la_{mn} \ra \iy  \text{ as } n \ra \iy,
\end{equation*}
satisfying $\la_{m1} > C_P^{-1}$. Furthermore, there exists an orthonormal basis $\{Y_{mn}\}_{n \in \N^*} \s  D(\mcA_m^{(2)})$ of $L^2(\La)$ such that each eigenpair $(\la_{mn}, Y_{mn})$ ($n \in \N^*$) solves the Sturm-Liouville eigenvalue problem
\begin{equation}\label{12.02.9}
	\begin{cases}
		\mcA_m^{(2)} Y_{mn} = \la_{mn} Y_{mn}, & \text{in } \La, \\
		Y_{mn}(1) = 0, \\
		\lim_{x_2 \ra 0^+} \left( x_2^\al \f{\df Y_{mn}}{\df x_2}(x_2) \right) = 0.
	\end{cases}
\end{equation}

\subsection{Method of separation of variables}\label{S3.2}

\begin{lemma}\label{12.02.L2}
	The linear span of $\{X_m Y_{mn}\}_{m,n \in \N^*}$ is dense in $H_\Ga^1(\Om;w)$, that is,
	\begin{equation*}
		H_\Ga^1(\Om;w) = \overline{\Span\left\{X_m(x_1)Y_{mn}(x_2) \colon m,n \in \N^*\right\}}^{\,H_\Ga^1(\Om;w)}.
	\end{equation*}
\end{lemma}

\begin{proof}
	First, note that for each $m,n \in \N^*$, since $X_m \in C^\iy(\ol{\La})$ with $X_m(0) = X_m(1) = 0$ and $Y_{mn} \in D(\mcA_m^{(2)}) \s  H_1^1(\La;w)$, the tensor product $\Phi_{mn}(x_1, x_2) := X_m(x_1) Y_{mn}(x_2)$ belongs to $H_\Ga^1(\Om;w)$. 
	
	Recall from Remark~\ref{10.07.R1} that $H_\Ga^1(\Om;w)$ is a Hilbert space endowed with the inner product
	\begin{equation*}
		(u, v)_{H_\Ga^1(\Om;w)} = \int_\Om w \nabla u \cdot \nabla v \, \df x = \int_\Om x_2^\al (\pt_{x_1} u \, \pt_{x_1} v + \pt_{x_2} u \, \pt_{x_2} v) \, \df x.
	\end{equation*}
	To show that $\Span\{\Phi_{mn} \colon m,n \in \N^*\}$ is dense in $H_\Ga^1(\Om;w)$, it suffices to prove that its orthogonal complement in $H_\Ga^1(\Om;w)$ is trivial. Let $u \in H_\Ga^1(\Om;w)$ satisfy
	\begin{equation}\label{12.02.10}
		(u, \Phi_{mn})_{H_\Ga^1(\Om;w)} = 0, \text{ for all } m,n \in \N^*.
	\end{equation}
	
	Fix any $m,n \in \N^*$. By Fubini's theorem, integration by parts with respect to $x_1$ (using the zero trace of $u$ on $\Ga_1^0 \cup \Ga_1^1$), and the definition of the eigenvalue problem for $Y_{mn}$, we compute
	\begin{equation*}
		\begin{split}
			(u, \Phi_{mn})_{H_\Ga^1(\Om;w)} 
			&= \int_\La x_2^\al Y_{mn}(x_2) \left( \int_\La \left[\pt_{x_1} u(x_1, x_2)\right] X_m'(x_1) \, \df x_1 \right) \df x_2 \\
			&\hspace{4.5mm} + \int_\La x_2^\al Y_{mn}'(x_2) \left( \int_\La \left[\pt_{x_2} u(x_1, x_2)\right] X_m(x_1) \, \df x_1 \right) \df x_2 \\
			&= (m\pi)^2 \int_\La x_2^\al u_m(x_2) Y_{mn}(x_2) \, \df x_2 + \int_\La x_2^\al u_m'(x_2) Y_{mn}'(x_2) \, \df x_2,
		\end{split}
	\end{equation*}
	where $u_m(x_2) = (u(\cdot, x_2), X_m(\cdot))_{L^2(\La)}$ belongs to $H_1^1(\La;w)$ by Fubini's theorem and the boundary condition $u = 0$ on $\Ga_2^1$. Since $Y_{mn} \in D(\mcA_m^{(2)})$ satisfies $\mcA_m^{(2)} Y_{mn} = \la_{mn} Y_{mn}$ with $Y_{mn}(1) = 0$ and $\lim_{x_2 \ra 0^+} x_2^\al Y_{mn}'(x_2) = 0$, integrating by parts in $x_2$ yields
	\begin{equation*}
		\begin{split}
			(u, \Phi_{mn})_{H_\Ga^1(\Om;w)} 
			&= \int_\La u_m(x_2) \left( -\pt_{x_2}(x_2^\al Y_{mn}'(x_2)) + (m\pi)^2 x_2^\al Y_{mn}(x_2) \right) \df x_2 \\
			&= \int_\La u_m(x_2) \mcA_m^{(2)} Y_{mn}(x_2) \, \df x_2 = \la_{mn} (u_m, Y_{mn})_{L^2(\La)}.
		\end{split}
	\end{equation*}
	Combining this identity with \eqref{12.02.10} and the fact that $\la_{mn} > 0$, we obtain
	\begin{equation*}
		(u_m, Y_{mn})_{L^2(\La)} = 0, \text{ for all } n \in \N^*.
	\end{equation*}
	Since $\{Y_{mn}\}_{n \in \N^*}$ is an orthonormal basis of $L^2(\La)$, it follows that $u_m = 0$ in $L^2(\La)$ for every $m \in \N^*$. Finally, because $\{X_m\}_{m \in \N^*}$ is also an orthonormal basis of $L^2(\La)$, Parseval's identity implies
	\begin{equation*}
		\|u\|_{L^2(\Om)}^2  = \sum_{m=1}^\iy \|u_m\|_{L^2(\La)}^2 = 0,
	\end{equation*}
	and hence $u = 0$ in $H_\Ga^1(\Om;w)$. This completes the proof.
\end{proof}

\begin{remark}\label{12.02.R6}
	Since $H_\Ga^1(\Om;w)$ is densely embedded in $L^2(\Om)$ (as $\mcD_\Ga(\ol{\Om}) \s  H_\Ga^1(\Om;w)$ is dense in $L^2(\Om)$) and the embedding $H_\Ga^1(\Om;w) \hra L^2(\Om)$ is continuous by Remark~\ref{10.07.R1}, it follows immediately from Lemma~\ref{12.02.L2} that $\Span\left\{X_m(x_1)Y_{mn}(x_2) \colon m,n \in \N^*\right\}$ is also dense in $L^2(\Om)$. Moreover, since $\{X_m\}_{m \in \N^*}$ and $\{Y_{mn}\}_{n \in \N^*}$ (for each $m \in \N^*$) are orthonormal bases of $L^2(\La)$, the family $\{X_m(x_1)Y_{mn}(x_2)\}_{m,n \in \N^*}$ forms an orthonormal basis of $L^2(\Om)$.
\end{remark}

With the above preparations, we expand the mild solution $y$ of \eqref{12.01.1} in the form
\begin{equation*}
	y(x_1,x_2,t) = \sum_{m=1}^\iy y_m(x_2,t) X_m(x_1),  \text{ with } y_m(x_2,t) = (y(\cdot,x_2,t), X_m)_{L^2(\La)}, 
\end{equation*}
where, for each $m \in \N^*$, $y_m$ solves the following one-dimensional degenerate parabolic equation:
\begin{equation}\label{12.02.11}
	\begin{cases}
		\pt_t y_m + \mcA_m^{(2)} y_m = f_m, & \text{in } \La_T, \\
		y_m(1,t) = 0, & t \in (0,T), \\
		\lim_{x_2 \ra 0^+} x_2^\al \pt_{x_2} y_m(x_2,t) = 0, & t \in (0,T), \\
		y_m(\cdot, 0) = y_m^0, & \text{in } \La, 
	\end{cases}
\end{equation}
with the projected source term and initial data given by
\begin{equation*}
	f_m(x_2,t) = ((\chi_\om f)(\cdot, x_2,t), X_m)_{L^2(\La)}, \quad y_m^0(x_2) = (y_0(\cdot,x_2), X_m)_{L^2(\La)}. 
\end{equation*}

\section{Controllability and non-controllability}\label{S4}

In this section, we establish the null controllability and non-controllability results for system \eqref{12.01.1} in the critical case $\al = 1$ and the strongly degenerate case $\al \in (1,2)$, respectively.

\begin{lemma}\label{12.02.L3}
	Let $\al \in [1,2)$. For all $m \in \N^*$, we have 
	\begin{equation*}
		\la_{m1} \leq C m^{2-\al}, 
	\end{equation*}
	where $\la_{m1}$ ($m \in \N^*$) is the first eigenvalue of $\mcA_m^{(2)}$ defined in \eqref{12.02.9}, and $C > 0$ is a constant depending only on $\al$ (independent of $m$). 
\end{lemma}

\begin{proof}
	Recall from the variational characterization (Rayleigh quotient) of the first eigenvalue $\la_{m1}$ of $\mcA_m^{(2)}$ that
	\begin{equation}\label{12.02.12}
		\la_{m1} = \inf_{v \in H_1^1(\La;w) - \{0\}} \f{\int_\La x_2^\al |\pt_{x_2} v(x_2)|^2 \, \df x_2 + (m\pi)^2 \int_\La x_2^\al |v(x_2)|^2 \, \df x_2}{\int_\La |v(x_2)|^2 \, \df x_2}.
	\end{equation}
	Fix a smooth cutoff function $\psi \in C^\iy([0, \iy))$ such that $\psi \not\equiv 0$ and $\supp \psi \s  [0, 1]$ (so that $\psi(s) = 0$ for all $s \geq 1$). For each $m \in \N^*$, define the scaled test function
	\begin{equation*}
		v_m(x_2) = \psi(m x_2), \text{ for } x_2 \in \La = (0,1).
	\end{equation*}
	Clearly, $v_m \in C_1^\iy(\ol{\La}) - \{0\} \s  H_1^1(\La;w) - \{0\}$ since $\supp v_m \s  [0, \f{1}{m}] \s  [0,1)$ for all $m \geq 2$ (and for $m=1$, we may simply take $\supp \psi \s  [0, \f{1}{2}]$ so that $v_m \in C_1^\iy(\ol{\La})$ holds uniformly for all $m \in \N^*$).
	
	Performing the change of variables $s = m x_2$, we compute
	\begin{equation*}
		\int_\La |v_m(x_2)|^2 \, \df x_2 = \int_0^\f{1}{m} |\psi(m x_2)|^2 \, \df x_2 = m^{-1} \int_0^1 |\psi(s)|^2 \, \df s,
	\end{equation*}
	and similarly,
	\begin{equation*}
		\begin{split}
			&\int_\La x_2^\al |\pt_{x_2} v_m(x_2)|^2 \, \df x_2 + (m\pi)^2 \int_\La x_2^\al |v_m(x_2)|^2 \, \df x_2 \\
			&= m^2 \int_0^\f{1}{m} x_2^\al |\psi'(m x_2)|^2 \, \df x_2 + (m\pi)^2 \int_0^\f{1}{m} x_2^\al |\psi(m x_2)|^2 \, \df x_2 \\
			&= m^{1-\al} \int_0^1 s^\al \left( |\psi'(s)|^2 + \pi^2 |\psi(s)|^2 \right) \df s.
		\end{split}
	\end{equation*}
	Substituting $v = v_m$ into \eqref{12.02.12} yields
	\begin{equation*}
		\la_{m1} \leq \f{m^{1-\al} \int_0^1 s^\al \left( |\psi'(s)|^2 + \pi^2 |\psi(s)|^2 \right) \df s}{m^{-1} \int_0^1 |\psi(s)|^2 \, \df s} = C m^{2-\al},
	\end{equation*}
	where 
	\begin{equation*}
		C := \f{\int_0^1 s^\al \left( |\psi'(s)|^2 + \pi^2 |\psi(s)|^2 \right) \df s}{\int_0^1 |\psi(s)|^2 \, \df s} > 0
	\end{equation*}
	depends only on $\al$ (and the fixed choice of $\psi$), and is independent of $m$. This completes the proof.
\end{proof}

\begin{lemma}\label{12.02.L4}
	Let $\al \in [1,2)$, $0 < a < b < 1$, and $\si \in (0,1)$. There exist an integer $m_0 \in \N^*$ and a constant $C > 0$, depending only on $\al$, $a$, $b$, and $\si$, such that for all $m \geq m_0$,
	\begin{equation*}
		\int_b^1 |Y_{m1}(x_2)|^2 \, \df x_2 \leq C m^{-2} e^{-2\si m(b-a)},
	\end{equation*}
where $Y_{m1}$ is the first normalized eigenfunction of $\mcA_m^{(2)}$ introduced in \eqref{12.02.9}.
\end{lemma}

\begin{proof}
	Fix $0 < a < b < 1$ and $\si \in (0,1)$. Set
	\begin{equation*}
		\wt{\si} := \f{1 + \si}{2} \in (\si, 1)  \text{ and }  a_1 := a + \f{1 - \si}{2(1 + \si)}(b - a) \in (a, b),
	\end{equation*}
	so that
	\begin{equation}\label{12.02.15}
		\wt{\si}(b - a_1) = \f{1 + \si}{2}\left(1 - \f{1 - \si}{2(1 + \si)}\right)(b - a) = \f{1 + 3\si}{4}(b - a) > \si(b - a).
	\end{equation}
	Let $\eta \in C^\iy([0,1])$ be a smooth cutoff function satisfying $0 \leq \eta \leq 1$, $\eta(x_2) = 0$ for $x_2 \in [0, a]$, and $\eta(x_2) = 1$ for $x_2 \in [a_1, 1]$, with $|\eta'| \leq C$ on $[0,1]$ for some positive constant $C$ depending only on $a$, $b$, and $\si$. Define the weight function
	\begin{equation*}
		\phi(x_2) = \max\{0, x_2 - a\}, \text{ for } x_2 \in (0,1).
	\end{equation*}
	
	Recall from Section~\ref{S3.1} that $Y_{m1} \in D(\mcA_m^{(2)})$ satisfies
	\begin{equation*}
		-\pt_{x_2}\left( x_2^\al \pt_{x_2} Y_{m1} \right) + (m\pi)^2 x_2^\al Y_{m1} = \la_{m1} Y_{m1}  \text{ in } \La, \quad Y_{m1}(1) = 0.
	\end{equation*}
	Set $v_m(x_2) := \eta(x_2) e^{\wt{\si} m \phi(x_2)} Y_{m1}(x_2)$. Since $\eta$ vanishes on $[0,a]$ and $Y_{m1}(1) = 0$, we have $v_m \in H_0^1(a,1)$. Multiplying the eigenvalue equation by $\eta^2 e^{2\wt{\si} m \phi} Y_{m1}$ and integrating by parts over $(a,1)$ yields
	\begin{equation}\label{12.02.13}
		\int_a^1 x_2^\al (\pt_{x_2} Y_{m1}) \pt_{x_2}\bigl( \eta^2 e^{2\wt{\si} m \phi} Y_{m1} \bigr) \, \df x_2 + \int_a^1 \left( (m\pi)^2 x_2^\al - \la_{m1} \right) \eta^2 e^{2\wt{\si} m \phi} |Y_{m1}|^2 \, \df x_2 = 0.
	\end{equation}
	Since $\phi'(x_2) = 1$ on $(a,1)$, expanding the derivative gives the pointwise identity 
	\begin{equation*}
		(\pt_{x_2} Y_{m1}) \pt_{x_2}\bigl( \eta^2 e^{2\wt{\si} m \phi} Y_{m1} \bigr) 
		= |\pt_{x_2} v_m|^2 - \bigl| (\eta' + \wt{\si} m \eta) e^{\wt{\si} m \phi} Y_{m1} \bigr|^2  \text{ on } (a,1).
	\end{equation*}
	Substituting this into \eqref{12.02.13}, we obtain
	\begin{equation}\label{12.02.14}
		\begin{split}
			&\int_a^1 x_2^\al |\pt_{x_2} v_m|^2 \, \df x_2 + \int_a^1 \left[ (\pi^2 - \wt{\si}^2) m^2 x_2^\al - \la_{m1} \right] \eta^2 e^{2\wt{\si} m \phi} |Y_{m1}|^2 \, \df x_2 \\
			&= \int_a^1 x_2^\al \left( |\eta'|^2 + 2\wt{\si} m \eta \eta' \right) e^{2\wt{\si} m \phi} |Y_{m1}|^2 \, \df x_2.
		\end{split}
	\end{equation}
	
	Because $\wt{\si} \in (0,1)$, we have $\pi^2 - \wt{\si}^2 > \pi^2 - 1 > 8$. Moreover, by Lemma~\ref{12.02.L3}, $\la_{m1} \leq C m^{2-\al}$ with $2 - \al \leq 1$ for some positive constant $C$ depending only on $\al$. Hence, there exists an integer $m_0 \in \N^*$, depending only on $\al$, $a$, and $\si$, such that for all $m \geq m_0$ and all $x_2 \in [a,1]$,
	\begin{equation*}
		(\pi^2 - \wt{\si}^2) m^2 x_2^\al - \la_{m1} \geq 8 a^\al m^2 - C m^{2-\al} \geq 4 a^\al m^2.
	\end{equation*}
	Dropping the nonnegative first term on the left-hand side of \eqref{12.02.14}, restricting the remaining left-hand integral to $[b,1] \s [a_1,1]$ (where $\eta \equiv 1$), and noting that $\supp \eta' \s [a, a_1]$ with $\|Y_{m1}\|_{L^2(\La)} = 1$, we deduce that for all $m \geq m_0$,
	\begin{equation*}
		\begin{split}
			4 a^\al m^2 e^{2\wt{\si} m (b - a)} \int_b^1 |Y_{m1}(x_2)|^2 \, \df x_2 
			&\leq 4 a^\al m^2 \int_a^1 \eta^2 e^{2\wt{\si} m \phi} |Y_{m1}|^2 \, \df x_2 \\
			&\leq \int_a^{a_1} \left( |\eta'|^2 + 2\wt{\si} m |\eta'| \right) e^{2\wt{\si} m (x_2 - a)} |Y_{m1}(x_2)|^2 \, \df x_2 \\
			&\leq C m e^{2\wt{\si} m (a_1 - a)}.
		\end{split}
	\end{equation*}
	Dividing both sides by $4 a^\al m^2 e^{2\wt{\si} m (b - a)}$ and using \eqref{12.02.15}, we conclude that for all $m \geq m_0$,
	\begin{equation*}
		\begin{split} 
			\int_b^1 |Y_{m1}(x_2)|^2 \, \df x_2 
			&\leq C m^{-1} e^{-2\wt{\si} m (b - a_1)} \\
			&= C m^{-1} e^{-2\left(\wt{\si}(b - a_1) - \si(b - a)\right)m} e^{-2\si m (b - a)} \leq C m^{-2} e^{-2\si m (b - a)},
		\end{split} 
	\end{equation*}
	where in the last step we used the elementary bound $m e^{-c m} \leq (ce)^{-1}$ for 
	\begin{equation*}
		c := 2\left(\wt{\si}(b - a_1) - \si(b - a)\right) > 0. 
	\end{equation*}
	This completes the proof.
\end{proof}

\subsection{Non-controllability for $\al \in (1,2)$}\label{S4.1}

\begin{theorem}\label{12.02.T2}
	Let $\al \in (1,2)$ and $a \in (0,1)$. For every nonempty open subset $\om \s (0,1) \ts (a,1)$ and every $T > 0$, the system \eqref{12.01.1} is not null controllable at time $T$.
\end{theorem}

\begin{proof}
	Suppose, to the contrary, that system~\eqref{12.01.1} is null
	controllable at some time $T>0$ from a fixed nonempty open set
	$\omega\subset(0,1)\times(a,1)$. By the standard duality
	characterization, there exists a constant
	$C_{\mathrm{o}}=C_{\mathrm{o}}(\alpha,\omega,T)>0$, independent of
	the terminal datum, such that every mild solution of
	\begin{equation}\label{12.02.16}
		\begin{cases}
			-\partial_t z-\operatorname{div}(x_2^\alpha\nabla z)=0,
			&\text{in }Q,\\
			x_2^\alpha\dfrac{\partial z}{\partial\nu}=0,
			&\text{on }\Gamma_2^0\times(0,T),\\
			z=0,&\text{on }\Gamma\times(0,T),\\
			z(\cdot,T)=z_T,&\text{in }\Omega,
		\end{cases}
	\end{equation}
	satisfies
	\begin{equation}\label{12.02.17}
		\|z(\cdot,0)\|_{L^2(\Omega)}^2
		\le C_{\mathrm{o}}\int_0^T\int_\omega |z(x,t)|^2\,dx\,dt,
		\qquad z_T\in L^2(\Omega).
	\end{equation}
	
	Apply Lemma~\ref{12.02.L4} with its two spatial parameters equal to
	$a/2$ and $a$, respectively, and with $\sigma=1/2$. There exist
	$m_0\in\mathbb N^*$ and $C_2>0$, independent of $m$, such that
	\[
	\int_a^1|Y_{m1}(x_2)|^2\,dx_2
	\le C_2m^{-2}e^{-am/2},\qquad m\ge m_0.
	\]
	For each such $m$, choose
	$z_{T,m}(x_1,x_2)=X_m(x_1)Y_{m1}(x_2)$. The associated adjoint
	solution is
	\[
	z_m(x_1,x_2,t)
	=e^{-\lambda_{m1}(T-t)}X_m(x_1)Y_{m1}(x_2).
	\]
	Since both eigenfunctions are normalized in $L^2(0,1)$,
	Lemma~\ref{12.02.L3} gives a constant $C_1>0$, independent of $m$,
	such that
	\begin{equation}\label{12.02.18}
		\|z_m(\cdot,0)\|_{L^2(\Omega)}^2
		=e^{-2\lambda_{m1}T}
		\ge e^{-2C_1Tm^{2-\alpha}}.
	\end{equation}
	On the other hand, the inclusion
	$\omega\subset(0,1)\times(a,1)$ yields
	\begin{equation}\label{12.02.19}
		\begin{split}
			\int_0^T\int_\omega |z_m(x,t)|^2\,dx\,dt
			&\le
			\left(\int_0^T e^{-2\lambda_{m1}(T-t)}\,dt\right)
			\int_a^1|Y_{m1}(x_2)|^2\,dx_2\\
			&=\frac{1-e^{-2\lambda_{m1}T}}{2\lambda_{m1}}
			\int_a^1|Y_{m1}(x_2)|^2\,dx_2\\
			&\le C_2T m^{-2}e^{-am/2}.
		\end{split}
	\end{equation}
	Combining \eqref{12.02.17}--\eqref{12.02.19}, we obtain
	\begin{equation}\label{12.02.20}
		1\le C_{\mathrm{o}}C_2T m^{-2}
		\exp\!\left(2C_1Tm^{2-\alpha}-\frac a2m\right),
		\qquad m\ge m_0.
	\end{equation}
	Because $\alpha\in(1,2)$, we have $0<2-\alpha<1$, and hence
	\[
	2C_1Tm^{2-\alpha}-\frac a2m\longrightarrow-\infty
	\quad\text{as }m\longrightarrow\infty.
	\]
	The right-hand side of \eqref{12.02.20} therefore tends to zero,
	which is a contradiction. This proves the theorem.
\end{proof}

\subsection{An equivalent null controllability condition for $\al = 1$}\label{S4.2}

\begin{lemma}\label{12.02.L5}
	Let $\al = 1$ and let $(\la_{m1}, Y_{m1})$ be the first eigenpair of $\mcA_m^{(2)}$ defined in \eqref{12.02.9}. Then there exist universal positive constants $C_1, C_2 > 0$ and an integer $m_0 \in \N^*$ such that for all $m \geq m_0$,
	\begin{equation}\label{12.02.21}
		0 < \la_{m1} - m\pi \leq C_1 m e^{-C_2 m},
	\end{equation}
and for each fixed $a \in (0,1)$, there exists a constant $C_3 = C_3(a)>0$, depending only on $a$, such that for all $m \geq m_0$,
	\begin{equation}\label{12.02.22}
		\int_a^1 |Y_{m1}(x_2)|^2 \, \df x_2 \leq C_3 e^{-2\pi m a}.
	\end{equation}
\end{lemma}

\begin{proof}
	We divide the proof into three steps.
	
	{\it Step 1}. Proof of the lower bound $\la_{m1} > m\pi$.
	
	Consider the explicit function $\phi_m(x_2) := e^{-m\pi x_2}$ for $x_2 \in (0, \iy)$. A direct differentiation yields
	\begin{equation}\label{12.02.23}
		\begin{split} 
		&-\pt_{x_2}\left( x_2 \pt_{x_2} \phi_m(x_2) \right) + (m\pi)^2 x_2 \phi_m(x_2) \\
		&= m\pi (1 - m\pi x_2) e^{-m\pi x_2} + (m\pi)^2 x_2 e^{-m\pi x_2} = m\pi \phi_m(x_2)
		\end{split} 
	\end{equation}
	for all $x_2 \in (0, \iy)$, together with $\lim_{x_2 \ra 0^+} x_2 \pt_{x_2} \phi_m(x_2) = 0$. Now, for any $v \in H_1^1(\La;w) - \{0\}$, writing $v(x_2) = \phi_m(x_2) g(x_2)$ with $g(x_2) := e^{m\pi x_2} v(x_2)$ (note that $g \in H_1^1(\La;w) - \{0\}$ since $e^{m\pi x_2}$ is smooth and bounded away from zero on $[0,1]$), we expand
	\begin{equation*}
		\begin{split}
			&\int_0^1 x_2 |\pt_{x_2} v|^2 \, \df x_2 + (m\pi)^2 \int_0^1 x_2 |v|^2 \, \df x_2 \\
			&= \int_0^1 x_2 \left| (\pt_{x_2} \phi_m) g + \phi_m (\pt_{x_2} g) \right|^2 \df x_2 + (m\pi)^2 \int_0^1 x_2 \phi_m^2 g^2 \, \df x_2 \\
			&= \int_0^1 x_2 \phi_m^2 |\pt_{x_2} g|^2 \, \df x_2 + \int_0^1 x_2 (\pt_{x_2} \phi_m) \pt_{x_2}(\phi_m g^2) \, \df x_2 + (m\pi)^2 \int_0^1 x_2 \phi_m^2 g^2 \, \df x_2.
		\end{split}
	\end{equation*}
	Integrating the middle term by parts on $(0,1)$ and noting that the boundary terms vanish (since $g(1) = e^{m\pi} v(1) = 0$ and $\lim_{x_2 \ra 0^+} x_2 (\pt_{x_2} \phi_m) \phi_m g^2 = 0$ as $g \in H_1^1(\La;w)$ implies $x_2 g^2(x_2) \ra 0$ as $x_2 \ra 0^+$), we obtain from \eqref{12.02.23} that
	\begin{equation}\label{12.02.24}
		\int_0^1 x_2 |\pt_{x_2} v|^2 \, \df x_2 + (m\pi)^2 \int_0^1 x_2 |v|^2 \, \df x_2 = \int_0^1 x_2 \phi_m^2 |\pt_{x_2} g|^2 \, \df x_2 + m\pi \int_0^1 |v|^2 \, \df x_2.
	\end{equation}
	Taking $v = Y_{m1}$ (so $g_m = e^{m\pi x_2} Y_{m1}$) and recalling $\|Y_{m1}\|_{L^2(\La)} = 1$, we find
	\begin{equation*}
		\la_{m1} - m\pi = \int_0^1 x_2 e^{-2m\pi x_2} |\pt_{x_2}(e^{m\pi x_2} Y_{m1})|^2 \, \df x_2 \geq 0.
	\end{equation*}
	Moreover, if $\la_{m1} = m\pi$, then $\pt_{x_2}(e^{m\pi x_2} Y_{m1}) \equiv 0$ in $(0,1)$, which implies $Y_{m1}(x_2) = c e^{-m\pi x_2}$ for some constant $c \neq 0$, contradicting the boundary condition $Y_{m1}(1) = 0$. Hence $\la_{m1} > m\pi$ for all $m \in \N^*$.
	
	{\it Step 2}. Proof of the upper bound in \eqref{12.02.21}.
	
	Let $\eta \in C^\iy([0,1])$ be a smooth cutoff function satisfying $0 \leq \eta \leq 1$, $\eta(x_2) = 1$ for $x_2 \in [0, \f{1}{2}]$, and $\eta(x_2) = 0$ for $x_2 \in [\f{3}{4}, 1]$. Set $v_m(x_2) := \phi_m(x_2) \eta(x_2) = e^{-m\pi x_2} \eta(x_2) \in C_1^\iy(\ol{\La}) - \{0\}$. Applying \eqref{12.02.24} with $g = \eta$ gives
	\begin{equation*}
		\int_0^1 x_2 |\pt_{x_2} v_m|^2 \, \df x_2 + (m\pi)^2 \int_0^1 x_2 |v_m|^2 \, \df x_2 - m\pi \int_0^1 |v_m|^2 \, \df x_2 = \int_0^1 x_2 e^{-2m\pi x_2} |\eta'(x_2)|^2 \, \df x_2.
	\end{equation*}
	Since $\supp \eta' \s [\f{1}{2}, \f{3}{4}]$, we have
	\begin{equation*}
		\int_0^1 x_2 e^{-2m\pi x_2} |\eta'(x_2)|^2 \, \df x_2 \leq \|\eta'\|_{L^\iy(\La)}^2 \int_\f{1}{2}^\f{3}{4} e^{-2m\pi x_2} \, \df x_2 \leq C e^{-m\pi}.
	\end{equation*}
	On the other hand, for all sufficiently large $m$,
	\begin{equation*}
		\int_0^1 |v_m|^2 \, \df x_2 \geq \int_0^\f{1}{2} e^{-2m\pi x_2} \, \df x_2 = \f{1 - e^{-m\pi}}{2m\pi} \geq \f{1}{4m\pi}.
	\end{equation*}
	By the Rayleigh quotient characterization of $\la_{m1}$, it follows that for all sufficiently large $m$,
	\begin{equation*}
		\la_{m1} - m\pi \leq \f{\int_0^1 x_2 e^{-2m\pi x_2} |\eta'(x_2)|^2 \, \df x_2}{\int_0^1 |v_m|^2 \, \df x_2} \leq 4\pi C m e^{-m\pi},
	\end{equation*}
	which proves \eqref{12.02.21} with $C_1 = 4\pi C$ and $C_2 = \pi$.

	{\it Step 3}. Proof of \eqref{12.02.22} with the exact exponential rate.
	
	Write $k=m\pi$, $\epsilon_m=\lambda_{m1}-k>0$, and choose the
	normalized first eigenfunction $Y=Y_{m1}$ to be positive on $(0,1)$.
	Set
	\[
	g(x_2)=e^{kx_2}Y(x_2),\qquad
	p(x_2)=x_2e^{-2kx_2},\qquad \rho(x_2)=e^{-2kx_2}.
	\]
	The eigenvalue equation becomes
	\[
	-(pg')'=\epsilon_m\rho g\quad\hbox{in }(0,1),
	\qquad g(1)=0.
	\]
	Here $g\in L^2(0,1)$ and $\int_0^1p|g'|^2\,dx_2<\infty$.
	Thus $q=pg'$ has an absolutely continuous representative on $[0,1]$,
	since $q'=-\epsilon_m\rho g\in L^1(0,1)$ and $q\in L^1(0,1)$.
	Its limit at zero must be zero: otherwise
	$\int_0^1p|g'|^2=\int_0^1|q|^2/p=\infty$.
	Consequently,
	\[
	p(x_2)g'(x_2)
	=-\epsilon_m\int_0^{x_2}e^{-2ks}g(s)\,ds<0.
	\]
	Moreover, Cauchy--Schwarz's inequality gives
	\[
	|g'(x_2)|\leq
	\epsilon_m e^{2k}x_2^{-1/2}\|g\|_{L^2(0,1)},
	\]
	so $g'$ is integrable near zero and $g(0)$ is finite. In particular,
	$0<g(x_2)\leq g(0)$, and the preceding identity implies
	\[
	-g'(x_2)\leq \epsilon_m e^{2kx_2}g(0).
	\]
	By \eqref{12.02.21}, after increasing $m_0$ independently of $a$, we have
	$e^2\epsilon_m/k\leq 1/2$ for all $m\geq m_0$.
	For $0\leq x_2\leq 1/k$, integration therefore yields
	\[
	g(x_2)\geq g(0)(1-\epsilon_m x_2e^2)
	\geq \tfrac12g(0).
	\]
	Using $\|Y\|_{L^2(0,1)}=1$ now gives
	\[
	1\geq \frac{g(0)^2}{4}\int_0^{1/k}e^{-2kx_2}\,dx_2
	=\frac{1-e^{-2}}{8k}g(0)^2.
	\]
	It follows that $|Y(x_2)|^2\leq 8k(1-e^{-2})^{-1}e^{-2kx_2}$.
	Hence, for every $a\in(0,1)$ and all $m\geq m_0$,
	\[
	\int_a^1|Y_{m1}(x_2)|^2\,dx_2
	\leq\frac{8k}{1-e^{-2}}\int_a^{\infty}e^{-2kx_2}\,dx_2
	=\frac{4}{1-e^{-2}}e^{-2\pi ma}.
	\]
	This proves \eqref{12.02.22} and completes the proof.
	\end{proof}

\begin{theorem}\label{12.03.T1}
	Let $\al = 1$, and let $\om \s (0,1) \ts (a,1)$ be a nonempty open subset for some $a \in (0,1)$. Then the system \eqref{12.01.1} is not null controllable at any time $T \in (0,a]$. 
\end{theorem}

\begin{proof}
We argue by contradiction, following a similar strategy to the proof of Theorem \ref{12.02.T2}. Suppose that the system \eqref{12.01.1} is null controllable at some time $T \in (0, a]$, so that the observability inequality \eqref{12.02.17} holds for solutions of the adjoint system \eqref{12.02.16}. 
	
	For each $m \geq m_0$ (where $m_0 \in \N^*$ is given in Lemma \ref{12.02.L5}), we choose the terminal data in \eqref{12.02.16} as
	\begin{equation*}
		z_{T,m}(x_1, x_2) = X_m(x_1) Y_{m1}(x_2) \in L^2(\Om).
	\end{equation*}
	Since $\om \s (0,1) \ts (a,1)$ and $\|X_m\|_{L^2(\La)} = 1$, applying \eqref{12.02.22} in Lemma~\ref{12.02.L5} yields
	\begin{equation*}
		\begin{split}
			\iint_{\om \ts (0,T)} |z_m(x_1, x_2, t)|^2 \, \df x \, \df t
			&\leq \int_0^T e^{-2\la_{m1}(T-t)} \left( \int_0^1 |X_m(x_1)|^2 \, \df x_1 \right) \left( \int_a^1 |Y_{m1}(x_2)|^2 \, \df x_2 \right) \df t \\
			&= \f{1 - e^{-2\la_{m1} T}}{2\la_{m1}} \int_a^1 |Y_{m1}(x_2)|^2 \, \df x_2 \leq \f{C_3}{2\la_{m1}} e^{-2\pi m a}.
		\end{split}
	\end{equation*}
	On the other hand, using \eqref{12.02.21} and $\|X_m\|_{L^2(\La)} = \|Y_{m1}\|_{L^2(\La)} = 1$, we have
	\begin{equation*}
		\|z_m(\cdot, 0)\|_{L^2(\Om)}^2 = e^{-2\la_{m1} T} \geq \exp\left(-2\pi m T - 2 C_1 T m e^{-C_2 m}\right).
	\end{equation*}
	Combining the above two estimates with the observability inequality \eqref{12.02.17}, we obtain for all $m \geq m_0$,
	\begin{equation*}
		\exp\left(-2\pi m T - 2 C_1 T m e^{-C_2 m}\right) \leq \f{C_{\mathrm{o}} C_3}{2\la_{m1}} e^{-2\pi m a},
	\end{equation*}
	or equivalently,
	\begin{equation*}
		\exp\left(2\pi m (a - T) - 2 C_1 T m e^{-C_2 m}\right) \leq \f{C_{\mathrm{o}} C_3}{2\la_{m1}}, \text{ for all } m \geq m_0.
	\end{equation*}
	Since $T \in (0, a]$, we have $a - T \geq 0$, and hence the left-hand side has a lower limit of at least $1$ as $m \ra \iy$, whereas the right-hand side converges to $0$ because $\la_{m1} \ra \iy$ as $m \ra \iy$. This yields a contradiction, completing the proof.
\end{proof}

\begin{theorem}\label{12.03.T2}
	Let $\al = 1$ and $\om = (0,1) \ts (a,b)$ with $0 < a < b < 1$. Then the system \eqref{12.01.1} is null controllable at time $T$ if and only if $T > a$.
\end{theorem}

\begin{proof}
	Necessity, including the endpoint $T=a$, follows from
	Theorem~\ref{12.03.T1}. We prove sufficiency for $T>a$ by an explicit
	unitary transformation and the positive-time conclusion of
	\cite[Theorem~1.2 and Remark~1.4]{Vanlaere}.
	
	Let
	\[
	D=(0,1)_s\times(0,\tfrac12)_q,\qquad
	(Uy)(s,q)=2\sqrt{s}\,y(2q,s^2).
	\]
	Since $dx_1\,dx_2=4s\,dq\,ds$, the map $U:L^2(\Omega)\to L^2(D)$
	is unitary. The strip $\omega$ is transformed into
	\[
	W=(\sqrt{a},\sqrt{b})\times(0,\tfrac12).
	\]
	For $y\in C_c^\infty(\Omega)$ and $v=Uy$, a direct calculation and
	integration by parts give
	\[
	4\int_\Omega x_2|\nabla y|^2\,dx
	=\int_D\left(|\partial_s v|^2+s^2|\partial_qv|^2
	-\frac{|v|^2}{4s^2}\right)\,ds\,dq.
	\]
	The right-hand side is first defined on $C_c^\infty(D)$ and then
	closed in the form norm. By Lemma~\ref{12.01.L2}, $C_c^\infty(\Omega)$
	is a form core for $\mathcal A$. Therefore $U$ identifies the original
	closed form with one quarter of the critical Hardy Friedrichs form
	on $D$. In particular, if $L$ denotes the Friedrichs realization of
	\[
	-\partial_s^2-s^2\partial_q^2-\frac1{4s^2},
	\]
	then $L=4U\mathcal A U^{-1}$. This also identifies the realization at
	the singular boundary $s=0$; no separate classical trace there is imposed.
	
	Set $\tau=t/4$,
	\[
	v(\tau)=Uy(4\tau),\qquad G(\tau)=4Uf(4\tau).
	\]
	The original system is thereby equivalent to
	\begin{equation}\label{12.03.7}
		\partial_\tau v+Lv=\chi_W G,
		\qquad 0<\tau<T/4,
		\qquad v(0)=Uy_0.
	\end{equation}
	The controls remain in $L^2$, since
	\[
	\int_0^{T/4}\|G(\tau)\|_{L^2(D)}^2\,d\tau
	=4\int_0^T\|f(t)\|_{L^2(\Omega)}^2\,dt.
	\]
	The system in \eqref{12.03.7} has the parameters $\gamma=1$ and
	$\nu=0$ of \cite[Theorem~1.2 and Remark~1.4]{Vanlaere}; its radial
	interval is $(0,1)$, its tangential manifold is the interval
	$(0,\tfrac12)$ with homogeneous Dirichlet boundary conditions,
	and the distance of the control strip from $s=0$ is $\sqrt a$.
	That result gives null controllability for every transformed time
	\[
	\tau_* > \frac{(\sqrt a)^2}{4(1+0)}=\frac a4.
	\]
	Thus $T>a$ implies null controllability of \eqref{12.03.7} at time
	$T/4$, and unitary equivalence gives null controllability of the
	original system at time $T$. Together with Theorem~\ref{12.03.T1},
	this proves the claimed equivalence.
\end{proof}

\end{document}